\documentclass[11pt]{amsart}
\usepackage[T1]{fontenc}
\usepackage[margin=3cm]{geometry}
\usepackage{amssymb}
\usepackage[hidelinks]{hyperref}
\numberwithin{equation}{section}
\newtheorem{theorem}{Theorem}[section]
\newtheorem{proposition}[theorem]{Proposition}
\newtheorem{corollary}[theorem]{Corollary}
\newtheorem{lemma}[theorem]{Lemma}
\newcommand{\R}{\mathbb R}
\title[Reflection symmetry and uniqueness of traveling waves]{Reflection symmetry and uniqueness of Allen--Cahn traveling waves}
\author{Jingwen Chen}
\address{Department of Mathematics, Faculty of Science,
University of Macau,\newline
E11, Avenida da Universidade, Taipa,
Macau}
\email{jingwenchen@um.edu.mo}
\author{Changfeng Gui}
\address{Department of Mathematics, University of Macau, Macau SAR, China\newline
Zhuhai UM Science and Technology Research Institute, Hengqin, Guangdong 519031, China}
\email{changfenggui@um.edu.mo}
\date{}
\begin{document}

\begin{abstract}
We consider fronts of the balanced Allen--Cahn equation traveling at positive speed and increasing from $-1$ to $1$ in the direction of propagation. In $\mathbb{R}^3$ we prove that all level sets of such a front share a vertical plane of symmetry. At each positive speed we construct a front with exactly one such plane. For a given potential and speed, we prove uniqueness up to translation among axially symmetric fronts in every dimension $N\ge2$, answering a question raised by Chen--Guo--Hamel--Ninomiya--Roquejoffre in 2007. Our reflection and uniqueness theorems imply that any two increasing fronts of the same speed in $\mathbb{R}^2$ differ by a translation, settling a question posed by Gui in 2012.
\end{abstract}
\maketitle

\section{Introduction}\label{sec:introduction}

For the balanced Allen--Cahn equation every one-dimensional front joining the two wells is stationary. A front traveling at positive speed must therefore depend on a transverse variable. For each $N\ge2$ and each positive speed, Chen--Guo--Hamel--Ninomiya--Roquejoffre~\cite{ChenEtAl2007} constructed an axially symmetric front in $\R^N$ increasing in the direction of propagation and decreasing in the radial direction. They left open its uniqueness up to translation and the problem of describing fronts without assuming axial symmetry.

For a given potential and speed, consider fronts increasing from $-1$ to $1$ in the direction of propagation. We prove uniqueness up to translation among axially symmetric fronts in every dimension $N\ge2$ and among all increasing fronts in $\R^2$. In $\R^3$ we show that every increasing front has a vertical plane of symmetry and that some have exactly one.

Consider the Allen--Cahn equation \(v_t=\Delta v-F'(v)\) in \(\R^N\). Throughout the paper we assume that the speed \(c\) is positive and the potential \(F\in C^3([-1,1])\) satisfies
\begin{equation}\label{eq:potential}
 F(\pm1)=F'(\pm1)=0,\qquad F''(\pm1)>0,
 \qquad F>0\text{ on }(-1,1).
\end{equation}
We allow \(F\) to have more than one critical point in \((-1,1)\).

Let \(v(X,z,t)=u(X,z-ct)\) be a traveling wave solution, where \(X\in\R^{N-1}\) and the wave propagates in the positive \(z\)-direction. For \(N=3\) write \(X=(x,y)\). Then \(u\) satisfies
\begin{equation}\label{eq:wave}
 \Delta u+c u_z-F'(u)=0\qquad\text{in }\R^{N-1}\times\R.
\end{equation}
A wave is axially symmetric if, up to translation, $u$ depends only on $|X|$ and $z$.

In $\R^2$ axial symmetry means evenness in $x$ after a translation. The second named author~\cite{Gui2012} proved this symmetry for increasing fronts when $F$ has a single critical point in $(-1,1)$. He asked whether every such front in higher dimensions is axially symmetric or a trivial extension of an axially symmetric front. Taniguchi~\cite{Taniguchi2019} gave counterexamples in $\R^3$ for which a horizontal section of a level set is a closed curve with unequal intercepts on the positive $x$- and $y$-axes. His fronts still have two perpendicular planes of symmetry, $x=0$ and $y=0$. Must all the level sets of an increasing front in $\R^3$ share a vertical plane of symmetry? Can there be exactly one such plane?

Allen--Cahn~\cite{AllenCahn1979} related the normal velocity of a phase boundary to its mean curvature. Since the level sets of a traveling wave move by translation, it is natural to compare them with translating graphs for mean curvature flow. By the classification of Hoffman--Ilmanen--Mart\'in--White~\cite{HIMW}, every complete translating graph in $\R^3$ has a vertical plane of symmetry. A tilted grim reaper has exactly one such plane. We obtain the same symmetry below by extending a two-dimensional front along an oblique line.

In the following theorem we prescribe the limit as $z\to+\infty$ on a single vertical line and make no assumption on the shape of the level sets at infinity.

\begin{theorem}\label{thm:reflection}
Let $u\in C^2(\R^3)$ solve \eqref{eq:wave}. Suppose that $-1<u<1$, $u_z\ge0$ and $\lim_{z\to+\infty}u(X_*,z)=1$ for some $X_*\in\R^2$. Then $u_z>0$ and $u(X,\pm\infty)=\pm1$ for every $X\in\R^2$. For some unit vector $n\in\R^2$ and $\beta\in\R$, $u$ is symmetric about the vertical plane $X\cdot n=\beta$, with $\partial_n u<0$ for $X\cdot n>\beta$ and $\partial_{nn}u<0$ on the plane.
\end{theorem}

For each $F$ and $c$ as above there is a wave with only one vertical plane of symmetry. Since $F''(\pm1)>0$, we may extend $F$ to a $C^3$ function positive outside $[-1,1]$. Chen et al.~\cite[Theorem~1]{ChenEtAl2007} constructed a two-dimensional wave $v(x,s)$ of speed $c/\sqrt{2}$ that is even in $x$, with $v_s>0$ everywhere and $v_x<0$ for $x>0$. Setting $u(x,y,z)=v(x,(z-y)/\sqrt{2})$, we obtain a wave of speed $c$ satisfying the hypotheses of Theorem~\ref{thm:reflection}. Since $u_x$ vanishes precisely on $x=0$ and $u_y=-u_z<0$, the only vertical plane of symmetry is $x=0$.

Taniguchi~\cite{Taniguchi2024} noted that for axially symmetric fronts the uniqueness question remained open even with the axis and the value at the origin fixed. We prove uniqueness without assuming radial monotonicity or prescribing the limits as $z\to\pm\infty$.

\begin{theorem}\label{thm:radial-uniqueness}
Let $N\ge2$. Any two solutions of \eqref{eq:wave} that are radial in $X$ about the same center and satisfy $-1<u<1$, $u_z\ge0$ and $\sup u=1$ differ by a vertical translation.
\end{theorem}

The second named author~\cite[p.~1055]{Gui2012} asked whether any two increasing fronts in $\R^2$ traveling at the same speed differ only by a translation.

\begin{corollary}\label{cor:planar-uniqueness}
A solution of \eqref{eq:wave} in $\R^2$ with $-1<u<1$, $u_z\ge0$ and $\lim_{z\to+\infty}u(x_*,z)=1$ for some $x_*\in\R$ is unique up to translation.
\end{corollary}
\begin{proof}
Since $F$ may have several critical points in $(-1,1)$, we apply Theorem~\ref{thm:reflection} to each solution extended to $\R^3$ independently of $y$. The plane of symmetry is the zero set of $\partial_n u$ and is therefore invariant under translations in $y$. Hence $n$ is parallel to the $x$-axis. After horizontal translations both solutions are even in $x$, and Theorem~\ref{thm:radial-uniqueness} applies.
\end{proof}

Chen et al.~\cite{ChenEtAl2007} proved that the zero level set of their axially symmetric front in $\R^3$ is asymptotic to a paraboloid of revolution. Theorem~\ref{thm:radial-uniqueness} and the next corollary characterize this front up to translation by the growth of one level set along two nonparallel rays. For $u$ as in Theorem~\ref{thm:reflection}, write $z=\gamma^s(X)$ for the level set $\{u=s\}$, $-1<s<1$.

\begin{corollary}\label{cor:two-rays}
The wave $u$ is axially symmetric if and only if for some $s\in(-1,1)$ the height $\gamma^s$ has a polynomial upper bound along an unbounded sequence on each of two nonparallel horizontal rays. If $u$ is not axially symmetric, there are horizontal coordinates in which $x=0$ is a reflection plane and the following estimates hold. Along each horizontal ray whose direction is not parallel to this plane, $\gamma^s(X)/|X|^m\to\infty$ for every $s\in(-1,1)$ and $m>0$. For every $\epsilon>0$ and compact subinterval $I$ of $(-1,1)$, there is $C$ such that
\[
 \gamma^s(x,y)\le C\left((1+|y|)^{1+\epsilon}
       +\exp\bigl((2\sqrt{F''(1)}+\epsilon)|x|\bigr)\right)
 \qquad (s\in I).
\]
\end{corollary}
The example following Theorem~\ref{thm:reflection} shows that one ray does not suffice, since $\gamma^s(0,y)=y+\gamma^s(0,0)$. For the two-dimensional wave $v$ used there, Chen et al.~\cite[Theorem~2 and Lemma~4.1]{ChenEtAl2007} give the asymptotics of the zero level curve and bound its horizontal distance from any fixed level curve at large heights. Thus $\log\gamma^s(x,0)\sim2\sqrt{F''(1)}\,|x|$, so the exponential rate is sharp.

Taniguchi~\cite{Taniguchi2019} conjectured that his construction gives the axially symmetric front of Chen et al. when the prescribed intercepts on the positive $x$- and $y$-axes are equal. We prove the conjecture in $\R^3$ under \eqref{eq:potential}, using Taniguchi's convention $U_z<0$.

\begin{corollary}\label{cor:equal-intercepts}
Let $U$ be a front in $\R^3$ obtained by Taniguchi's construction with potential $F$ and speed $c$. If $U(R,0,\zeta)=U(0,R,\zeta)$ for some $R>0$ and $\zeta\in\R$, then $U$ is rotationally symmetric about the $z$-axis. Up to vertical translation, $-U$ is the axially symmetric front of Chen et al. for the same speed and the potential $s\mapsto F(-s)$.
\end{corollary}

In the example following Theorem~\ref{thm:reflection}, $u$ is constant along lines parallel to $(0,1,1)$. Can a front be periodic in a direction without being constant along it?

\begin{corollary}\label{cor:period}
Let $u$ be as in Theorem~\ref{thm:reflection}. If $u$ has a nonzero period, then $u$ is constant in that direction and, after a horizontal rigid motion, has the form $v(x,az-by)$, where $a>0$, $a^2+b^2=1$ and $v$ is, up to translation, the two-dimensional wave of speed $ac$ in Corollary~\ref{cor:planar-uniqueness}. If $u$ has no nonzero period and is not axially symmetric, it has either one vertical reflection plane or two perpendicular vertical reflection planes.
\end{corollary}

\emph{Sketch of the proof.} To compare a front in $\R^3$ with its reflections, we study horizontal sections of its level sets at large heights. The section of the profile at height $cR^2$ occurs at $z=0$ at time $-R^2$, when the Gaussian in the monotonicity formula has spatial scale $R$. We therefore rescale parabolically as $R\to\infty$ and consider the limits of the energy measures and the phases. Monotonicity gives constant Gaussian energy in the limit and hence self-similarity for $t<0$. A fixed vertical translation of the rescaled wave amounts to a time shift tending to zero, so the limits are invariant under vertical translations. A flux identity bounds multiplicities and rules out junctions in horizontal sections. The classification of embedded self-shrinking curves then leaves a shrinking cylinder of multiplicity one or a vertical plane of multiplicity one or two. For a plane of multiplicity one the normals converge up to $t=0$. Since rescaling preserves the normal at the origin, this would give $u_z(0)=0$, a contradiction.

In the cylindrical case a horizontal translation leaves the leading term of the radius unchanged. We construct a small normal graph over a level set to reduce the error in the translator equation. The limits of the first Fourier coefficients of its radius then determine the axis, and the moving plane method gives axial symmetry.

In $\R^2$ the second named author~\cite{Gui2012} located the axis of symmetry from the two branches of the zero level curve at infinity. In $\R^3$ even the direction of a limiting plane of multiplicity two might depend on the sequence of dilations. At each large scale $R$ we choose the horizontal unit normal minimizing the second Gaussian moment of the energy and denote the minimum by $h^2$. The Gaussian energy tends to twice that of a plane through the origin. The square root of the gap at $R$ controls the variation of the normal between $R$ and $2R$. To estimate the decay of the gap we must control two terms in the stress identity for $h^2$, the Gaussian integrals of the absolute discrepancy and the tangential energy. Arguing by contradiction, we find a sequence of scales along which their sum is at least a fixed positive multiple of $h^2$. After dividing the normal coordinate by $h$ and passing to a subsequence, we obtain two layers of equal limiting mass. We can therefore recover the Hermite coefficients of the limiting midpoint by weighting the first Gaussian moment in this coordinate with Hermite polynomials in the other horizontal variable. Our choice of normal makes the mixed second moment zero, so the linear coefficient vanishes. For higher degrees we fix the normal at the initial scale and integrate the moment equations to infinity. The error estimates imply that all higher coefficients vanish, so the limiting midpoint is constant. A flux comparison and the stress identity show that the half-width is also constant. Testing this identity on each side of the midpoint, we find that the Gaussian integrals of the absolute discrepancy and the tangential energy are both $o(h^2)$ along this subsequence, a contradiction. For all large $R$ the stress and energy identities now bound $h^2$ by a constant times the derivative of the Gaussian energy with respect to $\log R$ plus a polynomially decaying error. The estimates along normal lines and the tangential components of the stress identity give the same bound for the gap. This differential inequality yields polynomial decay in $R$, so the variations of the normal over dyadic scales are summable. Thus the normals converge, say to the $x$-direction.

On the original scale we still have to locate the plane. For fixed $s\in(-1,1)$ and $0<\eta<1$, $u(x,y,z)=s$ has two roots in $x$ for large $z$ and $|y|\le z^\eta$. Their distance does not control how their midpoint varies with $y$. The normalized first Gaussian moment in $x$ tends to a constant $\beta$. For a translated wave we compare this moment at two scales. At the smaller scale the layers carry nearly equal energy near $(0,y,z)$, so the moment approximates the midpoint. At the larger scale the translation has negligible effect. The energy deficit and tail estimates control the change between scales. Thus the midpoints tend to $\beta$ uniformly in this range of $y$ and for $s$ in compact subintervals of $(-1,1)$.

Since the estimate does not cover all $y$, we tilt $x=\lambda$, $\lambda>\beta$, in opposite directions on either side of $y=0$. We apply the flux inequality in two prisms sharing a face in $y=0$. Near the top of each prism, the tilt ensures that the midpoint estimate applies wherever $u$ is not close to $-1$. As the tilt tends to zero, the fluxes across the common face cancel and the remaining boundary fluxes vanish. Comparison from both sides then yields symmetry about $x=\beta$.

For uniqueness, let $u,v$ be as in Theorem~\ref{thm:radial-uniqueness}. At large heights their radial profiles approach translates of the same one-dimensional front. This alone does not bound the height difference between the zero level sets as needed for sliding. Translate both waves vertically to vanish at the origin. Unless they coincide, $u-v$ changes sign. The flux inequality bounds the horizontal $L^2$ norms of the positive and negative parts of $e^{cz/2}(u-v)$ away from zero for large $z$. For the horizontal operator in the difference equation, the Rayleigh quotients of these parts are at least $-o(1)$ and their sum is uniformly positive. To bound the sum we use strict convexity of $F$ near the wells when the radii of the zero level sets are far apart, and orthogonality and the one-dimensional spectral gap otherwise. Either sign may give the larger quotient, so we consider the product of the norms. Its second derivative involves the sum of the quotients. The flux inequality and the individual bounds control the mixed term. Even after division by $e^{cz}$ the product must grow at least exponentially, contradicting the polynomial bound for the unweighted norms.

\subsection*{Acknowledgment}
The first named author is supported by the University of Macau Research Grant MYRG-SRG2026-00039-FSC and grant UMDF-TISF-I/2027/017/FSC. The second named author is supported by the National Natural Science Foundation of China Key Project (Grant No. 12531010), the University of Macau research grants CPG2024-00016-FST, CPG2025-00032-FST, CPG2026-00027-FST and MYRG-GRG2026-00139-FSC, the UMDF Professorial Fellowship of Mathematics, and the Science and Technology Development Fund of the Macao SAR (Grant Nos.\ 0003/2023/RIA1 and 0024/2023/RIB1).

\subsection*{AI declaration}
The second named author~\cite{Gui2012} raised the question of symmetry of traveling waves in higher dimensions and announced that the three-dimensional case would be treated in a forthcoming paper. The present paper is based on an earlier draft by the second named author. Prior to the use of AI, the authors had developed the main ideas and proof strategy and completed a preliminary draft. The authors used ChatGPT to assist with literature searches, the development and refinement of proofs, the strengthening of the main results, and the editing of the manuscript. The authors take full responsibility for the mathematical results, proofs and all other contents of this paper.

\section{Preliminaries}\label{sec:prelim}

In the first two lemmas we assume that $u$ solves \eqref{eq:wave} in $\R^N$, $N\ge2$, with $-1<u<1$, $u_z\ge0$ and $\lim_{z\to+\infty}u(X_*,z)=1$ for some $X_*\in\R^{N-1}$. Write $P=(X,z)$, $L_0=\Delta+c\partial_z$ and $e(u)=|Du|^2/2+F(u)$. Interior estimates bound $Du$ and $D^2u$ uniformly and, together with monotonicity, give $u(X,z+h)\to u^\pm(X)$ in $C^2_{\rm loc}$ as $h\to\pm\infty$. Since $u^+(X_*)=1$ and $u<1$, the strong maximum principle applied first to $1-u^+$ and then to $u_z$ implies $u^+\equiv1$ and $u_z>0$. Set $G(s)=\int_{-1}^s\sqrt{2F(q)}\,dq$. Let $g$ solve $g'=\sqrt{2F(g)}$ with $g(0)=0$. Then $g(\pm\infty)=\pm1$ and its energy is \(\sigma=G(1)=\int_{\R}(g')^2\).

\begin{lemma}\label{lem:columns}
The pointwise bounds \(|Du|^2\le 2F(u)\) and \(|Du_z|\le C u_z\) hold. If \(D\subset\R^{N-1}\) is a bounded Lipschitz domain and \(a\in\R\), then
\begin{equation}\label{eq:column-estimates}
 \int_{D\times\R}u_z^2\,dP\le\frac{\sigma}{c}\mathcal H^{N-2}(\partial D),
 \qquad \int_D e(u)(X,a)\,dX\le C\mathcal H^{N-2}(\partial D).
\end{equation}
Here \(C\) depends only on \(N,c,F\). The flux \(J(X,a)=\int_a^\infty u_z(X,s)D_Xu(X,s)\,ds\) satisfies
\begin{equation}\label{eq:upper-flux}
 |J(X,a)|\le\sigma-G(u(X,a)),\qquad
 \operatorname{div}_X J(X,a)=u_z(X,a)^2-e(u)(X,a)-c\int_a^\infty u_z(X,s)^2\,ds .
\end{equation}
\end{lemma}

\begin{proof}
In \cite{Gui2012} the gradient estimate of \cite{Modica1985} was extended to solutions of \eqref{eq:wave} in any dimension with $|u|\le1$ and $F\ge0$ on $[-1,1]$. In particular we need no information on $u^-$. Since $u_z>0$ solves $L_0u_z=F''(u)u_z$, the interior Harnack and $W^{2,p}$ estimates in \cite{GilbargTrudinger2001} with $p>N$ give $|Du_z|\le C u_z$ uniformly on unit balls.

For $|X-X_0|\le1$ the preceding bounds give $|D_X(u_zD_Xu)(X,s)|\le Cu_z(X,s)\le Cu_z(X_0,s)$. Since $\int_\R u_z(X_0,s)\,ds\le2$, we may differentiate $J$ under the integral. As $z\to+\infty$, $e(u)-u_z^2\to0$ locally uniformly. Integrating $u_z|D_Xu|\le\partial_zG(u)$ and $\operatorname{div}_X(u_zD_Xu)=\partial_z(e(u)-u_z^2)-cu_z^2$ from $a$ to $+\infty$ gives \eqref{eq:upper-flux}. Since $e(u)\ge u_z^2$ and $u_z(X,a)^2=-2\int_a^\infty u_z u_{zz}\,ds\le C\int_a^\infty u_z^2\,ds$, both $c\int_a^\infty u_z^2\,ds$ and $C^{-1}e(u)(X,a)$ are bounded by $-\operatorname{div}_X J$. We integrate over $D$ and use $|J|\le\sigma$ on $\partial D$. For the first inequality in \eqref{eq:column-estimates} we also let $a\to-\infty$.
\end{proof}

For $u^-(X)<s<1$, let $\gamma^s(X)$ be the unique height at which $u=s$. Since $u_z>0$, the field $p(X,s)=Du(X,\gamma^s(X))$ is locally $C^1$.

\begin{lemma}\label{lem:foliation}
For any open set $U\subset\R^N$ and $v\in C^1(U)$ with $u^-(X)<v(X,z)<1$,
\begin{equation}\label{eq:phase-field}
 \operatorname{div}\!\left(e^{cz}\int_u^v p(X,s)\,ds\right)
 =e^{cz}\left(e(v)-e(u)-\tfrac12|Dv-p(X,v)|^2\right).
\end{equation}
If $v\ge u$ and $v-u$ has compact support in $U$, then $\int_U(e(v)-e(u))\ge0$.
\end{lemma}

\begin{proof}
As in \cite{CabreErnetaFelipeNavarro2024}, we differentiate $p(X,u(X,z))=Du(X,z)$. By \eqref{eq:wave}, for fixed $s$ we have $e^{-cz}\operatorname{div}(e^{cz}p(X,s))=\partial_s(F(s)-|p(X,s)|^2/2)$. We obtain \eqref{eq:phase-field} by integrating from $u$ to $v$ and completing the square. If $v-u$ has compact support in $U$, we multiply by $e^{-cz}$ and integrate by parts over $U$. The left hand side becomes $c\int_U\int_u^v u_z(X,\gamma^s(X))\,ds\,dP$, which is nonnegative for $v\ge u$.
\end{proof}

Unless otherwise stated, we now take $N=3$ and assume the hypotheses of Theorem~\ref{thm:reflection}.

\begin{lemma}\label{lem:stationary}
Let $I$ be a compact subinterval of $(-1,1)$. If $u(P_j)\in I$ and $u_z(P_j)\to0$, then a subsequence of $u(P_j+\cdot)$ converges in $C^2_{\mathrm{loc}}(\R^3)$ to $g(n\cdot X-b)$ for some unit vector $n\in\R^2$ and $b\in\R$. In particular, $\inf_{\{u\in I\}}|Du|>0$.
\end{lemma}

\begin{proof}
Pass to a subsequence with $u(P_j+\cdot)\to U$ in $C^2_{\rm loc}$. Since $U_z\ge0$, $U_z(0)=0$ and $U(0)\in I$, it follows from the strong maximum principle that $U_z\equiv0$ and $-1<U<1$. To see that $U$ is stable, let $0\le\psi\in C_c^1(\R^3)$. For fixed small $s>0$ we have $u(P_j+\cdot)+s\psi<1$ for all large $j$. Applying Lemma~\ref{lem:foliation} to $u(P_j+\cdot)$ and letting $j\to\infty$, we find $\int_{\R^3}(e(U+s\psi)-e(U))\ge0$. Since $\Delta_XU=F'(U)$, the first variation vanishes and hence the second variation is nonnegative. By approximation in $H^1$ we may take $\psi=|\phi(X)|\eta(z/R)$ with $\phi\in C_c^\infty(\R^2)$ and $0\le\eta\in C_c^\infty(\R)$ nonzero. Dividing by $R$ and letting $R\to\infty$, we obtain the stability inequality in $\R^2$.

Since $D_XU$ is bounded and $-F'$ is Lipschitz, it follows from \cite[Theorem~1.1]{FarinaSciunziValdinoci2008} that $U$ is one-dimensional. On a fixed square of side $R$ we apply the slice estimate in \eqref{eq:column-estimates} to $u(P_j+\cdot)$ at $z=0$ and let $j\to\infty$. The constant $F(U)-|D_XU|^2/2$ is bounded in absolute value by the average of $e(U)$ on the square, which is at most $C/R$. Letting $R\to\infty$ gives $|D_XU|^2=2F(U)$. Thus $g^{-1}\circ U$ is one-dimensional with gradient of length one, hence equals $n\cdot X-b$. The uniform lower bound follows by compactness and $g'>0$.
\end{proof}

We now show that $u^-\equiv-1$. Otherwise choose $X_0$ with $u^-(X_0)>-1$. By Lemma~\ref{lem:stationary} applied at $(X_0,-j)$, we may assume after a horizontal rigid motion that $u^-(X)=g(x)$. In two dimensions this limit was excluded in \cite{Gui2012} when $F$ has a single interior critical point. Since $u\ge g(x)$, $|J(X,a)|\le A(x):=\sigma-G(g(x))$. As $a\to-\infty$, $(u_z^2-e(u))(X,a)\to-e(g)=A'(x)$ locally uniformly. Integrating \eqref{eq:upper-flux} over the triangle $D_R=\{0<x<R,\ |y|<Rx\}$ and letting $a\to-\infty$ gives
\[
 c\int_{D_R\times\R}u_z^2\,dP
 \le\int_{\partial D_R}A\,d\mathcal H^1+\int_{D_R}A'\,dX
 =2(\sqrt{1+R^2}-R)\int_0^R A(x)\,dx+4R^2A(R).
\]
The right side tends to zero by exponential decay of $A$ at $+\infty$, contradicting $u_z>0$ on $D_1\times\R$.

For uniqueness and reflection symmetry we use the following flux inequality. Let $u,v$ solve \eqref{eq:wave} in $\R^N$, $N\ge2$, and increase from $-1$ to $1$ in $z$. With the gradient fields $p_u,p_v$ defined before Lemma~\ref{lem:foliation}, the flux $\displaystyle \mathcal J=e^{cz}\int_{\min(u,v)}^u(p_u-p_v)(X,s)\,ds$ satisfies almost everywhere
\begin{equation}\label{eq:comparison-flux}
 \operatorname{div}\mathcal J\ge \tfrac12 e^{cz}\mathbf1_{\{u>v\}}|Du-p_v(X,u)|^2,
 \qquad |\mathcal J|\le Ce^{cz}(u-v)_+ .
\end{equation}
Indeed, on $\{u>v\}$ we add \eqref{eq:phase-field} for $(u,v)$ and $(v,u)$. The energy terms cancel and the left hand side is $-\operatorname{div}\mathcal J$. The field $\mathcal J$ is locally Lipschitz and vanishes on $\{u\le v\}$.

Suppose that in a connected domain $Du=p_v(X,u)$ wherever $u>v$. If $u=v$ at a point in the closure of the domain, then $u\le v$ throughout. Indeed, since $v_z>0$, the identity $v(X,z+a(X,z))=u(X,z)$ defines a $C^1$ function $a$. Wherever $a>0$ we have $v_z(X,z+a)Da=Du-p_v(X,u)=0$. Thus $a_+$ is constant, and this constant is zero by continuity at the point where $u=v$.

Choose neighborhoods of \(\pm1\) in \([-1,1]\) where \(F''\ge\mu>0\), and fix \(\kappa>0\) with \(\kappa^2+c\kappa<\mu\). In any dimension, suppose a solution \(u\) of \eqref{eq:wave} stays in one of these neighborhoods on a cube of half-side \(l\ge2\) centered at \(P\). Its distance \(d\) from the corresponding well satisfies \(L_0d\ge\mu d\) there and
\begin{equation}\label{eq:well-ball}
 d(P)+|Dd(P)|\le C e^{-\kappa l}.
\end{equation}
Indeed, for each face of the cube, \(2e^{-\kappa t}\) is a supersolution of \(L_0-\mu\), where \(t\) is the distance to that face. Comparing \(d\) with the sum of these supersolutions gives \(d\le Ce^{-\kappa l}\) on \(B_1(P)\). The gradient bound follows by interior estimates since \(|L_0d|\le C d\).

Let $U$ solve \eqref{eq:wave} with $|U|\le1$. Suppose that for some unit vector $n$ we have $U\to\pm1$ as $n\cdot P\to\pm\infty$, uniformly in the tangential variables. The drift is constant and $-F'$ decreases near both wells. It follows from \cite{BerestyckiHamelMonneau2000} that $U(P)=\phi(n\cdot P)$ with $\phi'>0$.

For a solution $v$ of $v_t=\Delta v-\varepsilon^{-2}F'(v)$ write $e_\varepsilon(v)=\varepsilon|Dv|^2/2+F(v)/\varepsilon$. Its Gaussian energy with pole $(P_0,t_0)$, $t_0>t$, is
\[
 \int_{\R^3}\frac{1}{4\pi(t_0-t)}
       \exp\!\left(-\frac{|P-P_0|^2}{4(t_0-t)}\right)e_\varepsilon(v)(P,t)\,dP .
\]
With this normalization a plane of density $\sigma$ has Gaussian energy $\sigma$ whenever $P_0$ lies on the plane. The Gaussian monotonicity formula for smooth mean curvature flow in \cite{Huisken1990} was extended to the Allen--Cahn equation in \cite{Ilmanen1993}, where convergence to a Brakke flow was also proved. In particular, the integral is nonincreasing in $t$ at a fixed pole when the discrepancy $\varepsilon|Dv|^2/2-F(v)/\varepsilon$ is nonpositive.

By \cite[Corollary~10.45]{ColdingMinicozzi2012}, a complete embedded self-shrinking curve without boundary and with polynomial length growth is a line or a circle. We use this classification for the horizontal sections of the limiting flows in Section~\ref{sec:backward}.

\section{Tangent flows at infinity}\label{sec:backward}

Write $e_z$ for the unit vector in the $z$-direction. The rescalings $v_\varepsilon(P,t)=u(P/\varepsilon-ct e_z/\varepsilon^2)$ solve $(v_\varepsilon)_t=\Delta v_\varepsilon-\varepsilon^{-2}F'(v_\varepsilon)$. We call a subsequential Brakke limit at negative times a tangent flow at infinity. Its mass measures are $\mu_t/\sigma$, where $\mu_t$ is the limit of $e_\varepsilon(v_\varepsilon)\,dP$ along the chosen subsequence. The positive and negative phases are the sets where the local $L^1$ limit of $G(v_\varepsilon)$ equals $\sigma$ and $0$, respectively.

\begin{proposition}\label{prop:backward-list}
At each $t<0$ every tangent flow at infinity is the product of $\R e_z$ with either the circle $\{|X|=\sqrt{-2t}\}$ of multiplicity one or a stationary line through the origin of multiplicity one or two. Up to null sets, the planar positive phase is the disk bounded by the circle, a half-plane bounded by the line of multiplicity one, or the empty set for a line of multiplicity two. For a given wave all tangent flows at infinity have the same type and multiplicity.
\end{proposition}
\begin{proof}
We first show that the rescaled energy measures, divided by $\sigma$, converge along a subsequence to an integral Brakke flow for $t<0$. For any fixed $t$ put $v=v_\varepsilon(\cdot,t)$. Integrating the slice estimate in $z$ and rescaling, we find $\int_{B_r}e_\varepsilon(v)\le Cr^2$ on every ball. To prove integrality and determine the parity of the multiplicity, we count intersections of a fixed level set with lines normal to a tangent plane of the limit. We adapt the argument of Tonegawa~\cite{Tonegawa2003} as developed by Takasao--Tonegawa~\cite{TakasaoTonegawa2016}. Since $F$ may have several critical points in $(-1,1)$, the sign condition on $F'$ used in Lemma~4.5 of the latter paper need not hold. Here the discrepancy is already nonpositive by Lemma~\ref{lem:columns}. At the points selected in the counting argument, the comparison with a one-dimensional profile in \cite[proof of Proposition~7.3]{TakasaoTonegawa2016} still applies since $g'=\sqrt{2F(g)}>0$ and $F$ vanishes quadratically at both wells. For every $P_0$, the function $P\mapsto v(P_0+\varepsilon P)$ is a translate of $u$, so the bounds on $Du$ and $D^2u$ give the required uniform $C^{1,1/2}$ estimate.

To obtain the estimate near the wells in \cite[(7.77)]{TakasaoTonegawa2016}, note that $|F'(s)|\le CF(s)-2sF'(s)$ on $[-1,1]$, since $-2sF'(s)\ge|F'(s)|$ near the wells and $F>0$ in between. Multiplying $\varepsilon\Delta v+cv_z=F'(v)/\varepsilon$ by $2v$ gives
\[
 \frac{|F'(v)|}{\varepsilon}\le Ce_\varepsilon(v)-\operatorname{div}(2\varepsilon vDv+cv^2e_z).
\]
We integrate over $B_r$. The boundary integral is $O(r^2)$ since $\varepsilon|Dv|\le C$. Hence by the mass bound, $\int_{B_r}|F'(v)|/\varepsilon\le Cr^2$. By convexity near the wells, for small $b>0$ we have $F(v)\le b|F'(v)|$ on $|v|\ge1-b$. Since $e_\varepsilon(v)\le 2F(v)/\varepsilon$,
\[
 \int_{B_r\cap\{|v|\ge1-b\}}e_\varepsilon(v)\le 2b\int_{B_r}\frac{|F'(v)|}{\varepsilon}\le Cbr^2 .
\]
For fixed $b>0$, we have $|Du|^2\ge 2(1-b)F(u)$ whenever $|u|\le1-b$ and $u_z$ is sufficiently small. Indeed, if this failed along a sequence with $u_z\to0$, we could apply Lemma~\ref{lem:stationary} to the corresponding translates of $u$, contradicting $g'^2=2F(g)>0$. Thus $F(u)-|Du|^2/2\le bF(u)+C_bu_z^2$ on $|u|\le1-b$. Rescaling and using the estimate near the wells and $\int_{B_r}\varepsilon v_z^2\le C\varepsilon r$ from \eqref{eq:column-estimates}, we obtain
\[
 0\le\frac1{r^2}\int_{B_r}\left(\frac{F(v)}{\varepsilon}-\frac{\varepsilon}{2}|Dv|^2\right)
 \le Cb+C_b\frac{\varepsilon}{r}.
\]
Letting $\varepsilon/r\to0$ and then $b\downarrow0$ gives equipartition uniformly in the center of the ball and in $t$.

For each $\chi\in C_c^\infty(\R^3)$ the local energy identity gives $(d/dt)\int\chi^2e_\varepsilon(v_\varepsilon)\le C_\chi$ and bounds $\iint\varepsilon |(v_\varepsilon)_t|^2$ on compact cylinders. These bounds and the inequality $|DG(v_\varepsilon)|\le e_\varepsilon(v_\varepsilon)$ used in \cite{Modica1987} allow us to apply the local arguments in \cite[proofs of Propositions~5.2 and~8.4]{TakasaoTonegawa2016} on compact time intervals. A diagonal argument gives a subsequence along which, for every $t$, the energy measures converge as Radon measures and $G(v_\varepsilon)/\sigma$ converges in $L^1_{\rm loc}$ to the characteristic function of a set of locally finite perimeter. This function is locally $1/2$-H\"older continuous in time with values in $L^1_{\rm loc}$.

For almost every $t<0$ and each $m\in\mathbb N$, Fatou's lemma and weak compactness give a further subsequence, depending on $t,m$, along which the dissipation measures $\varepsilon |(v_\varepsilon)_t|^2\,dP$ converge weakly in $B_{m+1}(0)$. By the local argument in \cite[proof of Proposition~6.11]{TakasaoTonegawa2016}, the varifolds with weight $e_\varepsilon(v)\,dP$ and tangent planes $(Dv)^\perp$ converge in $B_m(0)$ to the rectifiable varifold with weight $\mu_t$. Since $\mu_t(B_r)\le Cr^2$, the atoms of the limiting dissipation measure form a $\mu_t$-null set.

At $\mu_t$-almost every $P_0\in B_m(0)$, take $r\downarrow0$ and choose $\varepsilon=o(r)$ along this subsequence by a diagonal argument. We may thus assume that after dilation by $1/r$ about $P_0$ the varifolds converge to the tangent plane with its density and $G(v)/\sigma$ converges in $L^1_{\rm loc}$ to a constant or the indicator of a half-space. In the latter case $|DG(v)|\le e_\varepsilon(v)$ and lower semicontinuity of total variation imply that the half-space has zero perimeter off the tangent plane, so this plane is its boundary. In the notation of \cite[proof of Theorem~7.7]{TakasaoTonegawa2016}, the uniform equipartition estimate gives (7.70). By Cauchy's inequality and the quadratic mass bound, the left hand side of (7.72) is
\[
 \frac1r\int_{B_{3r}(P_0)}\varepsilon |(v_\varepsilon)_t||Dv|\,dP
 \le C\left(\int_{B_{3r}(P_0)}\varepsilon |(v_\varepsilon)_t|^2\,dP\right)^{1/2}=o(1),
\]
since the limiting dissipation measure has no atom at $P_0$. The integrand in (7.73) is bounded by the energy density times the squared sine of the angle with the limiting plane, so its integral tends to zero by varifold convergence.

We still write $v$ for the rescaled function. Dilation by $1/r$ replaces $\varepsilon$ by $\varepsilon/r$ and divides the energy by $r^2$, preserving the quadratic mass bound. Given $s>0$, choose $b>0$ so small that the energy in $B_3\cap\{|v|\ge1-b\}$ is at most $s$, as in (7.77). Since the selection in Takasao--Tonegawa~\cite[(7.78)]{TakasaoTonegawa2016} is restricted to $|v|\le1-b$, we take $L$ and $\varrho$ as in Proposition~7.3 with $b/2$ in place of $b$. Decrease $\varrho$ if necessary for Proposition~7.2 and choose a fixed threshold no larger than $\varrho/C$ in (7.78). By the quadratic mass bound and nonpositivity of the discrepancy, (7.78) implies (7.2)--(7.4). At radius $4L\varepsilon/r\le1$ the integral of the absolute discrepancy and the tangential energy is thus at most $\varrho(4L\varepsilon/r)^2$, as required in (7.18). By (7.79), the excluded points of $B_2\cap\{|v|\le1-b\}$ carry $o(1)$ energy. At a fixed level we can therefore bound the number of selected points on each line normal to the tangent plane as in (7.82). The coarea argument in the proof of Theorem~7.7 then gives integer multiplicity for $\mu_t/\sigma$. Comparing the phases at the ends of the normal segments as in the proof of Proposition~8.4, we conclude that the multiplicity is odd on the reduced boundary of the positive phase and even elsewhere, up to a $\mu_t$-null set.

To prove Brakke's inequality we follow Takasao--Tonegawa~\cite[proofs of Propositions~8.2 and~8.3]{TakasaoTonegawa2016} with the transport field set to zero. Their first variation estimate (8.1) and the local dissipation bound give a generalized mean curvature $H\in L^2_{\rm loc}(d\mu_t\,dt)$. For almost every $t$ the varifold with weight $\mu_t/\sigma$ is integral, so by Brakke~\cite[\S~5.8]{Brakke1978} $H$ is perpendicular to the tangent plane at $\mu_t$-almost every point.

Fix $t_1<t_2<0$ and let $0\le\phi\in C_c^2(\R^3\times(-\infty,0))$ have spatial support in a ball $B$. In the local energy identity (8.5) the energy measures converge at both endpoints, and the term involving $\partial_t\phi$ converges by the local mass bound and dominated convergence. To control the dissipation where $\phi$ vanishes, we increase its weight on $B$ from $\phi$ to $\phi+\delta$. The local dissipation bound gives an error of $O(\delta)$ on $[t_1,t_2]$, uniformly in $\varepsilon$. For fixed $\delta>0$, Cauchy's inequality gives
\[
 -\int_B\varepsilon\bigl((\phi+\delta)|(v_\varepsilon)_t|^2+(v_\varepsilon)_t Dv_\varepsilon\cdot D\phi\bigr)\,dP
 \le C_{\phi,\delta}-\frac\delta2\int_B\varepsilon|(v_\varepsilon)_t|^2\,dP .
\]
By Fatou's lemma applied to $C_{\phi,\delta}$ minus the left hand side, it suffices to estimate the pointwise upper limit as $\varepsilon\to0$. If this upper limit is finite, the dissipation on $B$ is bounded along any subsequence realizing it. The subsequence may depend on $t$, but for almost every $t$ the varifold limit in $B$ is uniquely determined by $\mu_t$. In the first variation formula (6.42) with test field $D\phi$, the discrepancy term tends to zero by equipartition. Together with (8.1) this bounds the upper limit by $\int(D\phi\cdot H-\phi|H|^2)\,d\mu_t$. Letting $\delta\downarrow0$ gives Brakke's inequality between $t_1$ and $t_2$. Thus $\mu_t/\sigma$ defines an integral Brakke flow.

For the unscaled traveling wave, the Gaussian energy at each fixed pole has a finite positive limit as $t\to-\infty$ by monotonicity and quadratic growth. After scaling by $|t|^{-1/2}$, the Gaussians for any two fixed poles differ by $o(1)$ on bounded sets. Quadratic growth controls both tails, so the limit is independent of the pole and by monotonicity bounds the Gaussian energy at every pole and time. At the pole $(0,0)$ the Gaussian energy of $v_\varepsilon$ at $t<0$ equals that of the original wave at $t/\varepsilon^2$. Since the energy measures converge at every time with the same tail bound, the Gaussian integral of $\mu_t$ at this pole is constant for $t<0$.

We follow Ilmanen~\cite[Lemma~7 and Step~2 in the proof of Lemma~8]{IlmanenSingularities} on any interval $[t_1,t_2]\subset(-\infty,0)$. Gaussian decay and the quadratic mass bound make the cutoff error on $B_{2R}\setminus B_R$ tend to zero uniformly on this interval. Equality in the monotonicity formula gives $H=-P^\perp/(2|t|)$ for $d\mu_t\,dt$-almost every $(P,t)$, where $P^\perp$ is the projection of $P$ onto the normal line. For $0\le\phi\in C_c^2(\R^3)$ set $\psi(P,t)=|t|^{-1}\phi(P/\sqrt{|t|})$. Substituting for $H$ and using the first variation formula with vector field $\psi P/(2|t|)$, we find that the spatial integral in Brakke's inequality for $\psi$ vanishes for almost every $t$. Since $t_1,t_2$ are arbitrary, the measures $|t|^{-1}\mu_t(\sqrt{|t|}\,\cdot)$ are nonincreasing in $t$. They have the same integral against the strictly positive weight $e^{-|P|^2/4}$ and hence coincide for all $t<0$.

The identity $v_\varepsilon(X,z+a,t)=v_\varepsilon(X,z,t-\varepsilon a/c)$ also holds for $e_\varepsilon(v_\varepsilon)$ and $G(v_\varepsilon)$. Moving the time shift onto a spacetime test function gives vertical translation invariance in the limit. This holds at every $t<0$ since $\mu_t$ is weakly continuous by self-similarity and the phase indicator is continuous in $L^1_{\rm loc}$. Thus $\mu_t=\sigma\mu\otimes dz$, since $\mu_t(A\times\cdot)$ is a multiple of Lebesgue measure for each bounded Borel set $A\subset\R^2$. The phase indicator is independent of $z$ almost everywhere, so the positive phase is $E\times\R$ up to null sets. Both $\mu$ and $E$ may depend on $t$.

To bound multiplicities and exclude junctions, we prove the following inequality for almost every $t<0$. Take the signed distance to the boundary of a smooth bounded planar domain to be negative inside. Let $A$ be the region where this distance is less than $s$. For almost every sufficiently small $s$,
\begin{equation}\label{eq:backward-outward}
 \mu(A)\le\mathcal H^1(\partial A\cap E^{(0)}),
\end{equation}
where $E^{(0)}$ denotes the set of points of density zero of $E$. Fix $t<0$ at which both the parity conclusion and the equation for $H$ hold. Set $v=v_\varepsilon(\cdot,t)$. For each rescaled height $z$, test \eqref{eq:upper-flux} at height $z/\varepsilon-ct/\varepsilon^2$ with $\chi(\varepsilon X)$, $0\le\chi\in C_c^1(\R^2)$, and average in $z$ against $0\le\eta\in C_c^1(\R)$ with $\int\eta=1$. Rescaling and dropping the nonnegative dissipation, we obtain
\[
 \int\chi\eta\,e_\varepsilon(v)\,dP
 \le \int\chi\eta\,\varepsilon v_z^2\,dP
    +\int\eta(\sigma-G(v))|D_X\chi|\,dP .
\]
The first term on the right tends to zero by Lemma~\ref{lem:columns}. Since $e_\varepsilon(v)\,dP\rightharpoonup\sigma\mu\otimes dz$ and $G(v)\to\sigma\mathbf1_E$ in local $L^1$, we conclude that $\int\chi\,d\mu\le\int_{E^c}|D\chi|\,dX$. To obtain \eqref{eq:backward-outward}, take cutoffs depending on the signed distance to $\partial A$ and use the coarea formula. By approximation we may use disks and rounded polygons.

After dilating this slice by $(-t)^{-1/2}$, we still write $\mu$ for the Euclidean length measure counted with multiplicity and $E$ for the planar positive phase. By self-similarity, the rescaled support with its integer multiplicities defines a stationary varifold in the metric $e^{-|X|^2/2}dX^2$. The structure theorem in \cite{AllardAlmgren1976} shows that this varifold consists locally of finitely many geodesic arcs. At each vertex the outgoing unit tangent vectors, counted with multiplicity, sum to zero. The tangent cone at any point of the support consists of rays of positive integer multiplicity. By lower semicontinuity, $|D\mathbf1_E|\le\mu$, so the phase is constant a.e. between adjacent arcs. Under dilation about this point, the length measures of the arcs converge weakly to those of the tangent rays with the same multiplicities, and the positive phase converges in local $L^1$ to a union of sectors. Hence $\int\chi\,d\mu\le\int_{E^c}|D\chi|$ and consequently \eqref{eq:backward-outward} hold also on the tangent cone. Take a thin rectangle about a segment of a ray away from the vertex. Letting its width tend to zero, we see that the multiplicity is at most the number of sides of the ray adjacent to the negative phase. Thus the positive phase cannot occur on both sides. By parity the multiplicity is one if the phases differ and two otherwise.

Every sector of the negative phase has opening angle at least $\pi$. Otherwise, let $\theta<\pi$ be the opening angle of such a sector and $m_1,m_2$ the multiplicities of its bounding rays. Take the triangle with unit sides along these rays and enlarge it slightly past both rays. The sector across the $i$th ray is negative precisely when $m_i=2$, so the side displaced past that ray contributes $m_i-1$ in the limit. Thus the mass of the enlarged triangle tends to $m_1+m_2$, whereas the right side of \eqref{eq:backward-outward} tends to $m_1+m_2-2+2\sin(\theta/2)$, a contradiction. If both phases occur, there is therefore just one negative sector bounded by two rays of multiplicity one, which are opposite by balance. If only the negative phase occurs, there are at most two rays, which by balance form a line of multiplicity two. In either case the two geodesic arcs have opposite tangent rays and equal multiplicity, so they join smoothly by uniqueness for the geodesic equation.

Each component is a smooth embedded self-shrinking curve without boundary, complete in the Euclidean metric since it is closed in the plane. The quadratic mass bound for $\sigma\mu\otimes dz$ gives $\mu(B_R)\le CR$. By the classification recalled in Section~\ref{sec:prelim}, each component is either a line through the origin or the circle of radius $\sqrt2$ centered there. There is only one component, since distinct such curves intersect. In the circular case, applying \eqref{eq:backward-outward} to disks with radii decreasing to $\sqrt2$ from above forces multiplicity one and the negative phase outside. The phase inside is then positive by parity. At the pole $(0,0)$ the Gaussian energy divided by $\sigma$ is $\sqrt{2\pi/e}$ for the shrinking cylinder and equals the multiplicity for a plane. Since the limit of the Gaussian energy is independent of the subsequence, so are the type and multiplicity.

Self-similarity now determines $\mu_t$ at every negative time. The description of the phases extends to all $t<0$ by local $L^1$ continuity in time.
\end{proof}

To exclude a plane of multiplicity one and to treat the cylinder, we need convergence of the normals under \eqref{eq:potential}. The second-order estimates in \cite{NguyenWang2024} are for the quartic potential. Following \cite{Wang2017,NguyenWang2020}, we prove decay of the height excess.

Let $v_j$ be parabolic rescalings and translations of the wave with $\varepsilon_j\to0$, and set $e_j=e_{\varepsilon_j}(v_j)$, $f_j=\partial_t v_j$. As in \cite{FischerLauxSimon2020}, for each constant unit vector $n$ we set
\[
 D_j=e_j-\partial_nG(v_j)=\frac{|\varepsilon_jDv_j-G'(v_j)n|^2}{2\varepsilon_j}.
\]
The local energy identity gives
\begin{equation}\label{eq:relative-entropy}
 \partial_t D_j=\operatorname{div}\bigl((\varepsilon_j Dv_j-G'(v_j)n)f_j\bigr)-\varepsilon_j f_j^2 .
\end{equation}

\begin{lemma}\label{lem:unit-diffuse}
Suppose that in an open spacetime cylinder $e_j\,dP\,dt\rightharpoonup\sigma\mathcal H^2\lfloor\Pi\otimes dt$ for a fixed plane $\Pi$ and $G(v_j)/\sigma$ converges in $L^1_{\rm loc}$ to the indicator of one side of $\Pi$. Then $Dv_j/|Dv_j|$ converges to the unit normal pointing into that side, uniformly on $\{v_j\in I\}$ in each compact subcylinder for every compact subinterval $I$ of $(-1,1)$.
\end{lemma}
\begin{proof}
Enlarge $I$ so that $0$ and the original interval lie in its interior and $F''>0$ on $[-1,1]\setminus I$. Let $\xi$ be the signed distance to $\Pi$, positive on the side where the limiting phase is one. Put $n=D\xi$ and denote the tangential coordinates by $Y$. Since the discrepancy is nonpositive, the matrix $M_j=e_j\mathrm{Id}-\varepsilon_j Dv_j\otimes Dv_j$ satisfies $0\le M_j\le e_j\mathrm{Id}$. The slice estimate in \eqref{eq:column-estimates} gives $\int_{B_R(P)}e_j\le CR^2$ for all balls and times. On a parabolic cylinder $C_r=B_r(P_0)\times(t_0-r^2,t_0+r^2)$, write $H_j(r)=r^{-6}\iint_{C_r}\xi^2 e_j$ for the height excess, where $\xi$ is measured from the plane at this scale, initially $\Pi$. For centers in a fixed compact subcylinder, choose $r_0>0$ so that $C_{2r_0}$ stays in the given cylinder. By convergence of the energy measures and the mass bound, $H_j(r_0)=o(1)$ uniformly in the center.

If $(P,t)\in C_{r/2}$ and $v_j(P,t)\in I$, the bound $\varepsilon_j|Dv_j|\le C$ gives a positive lower bound for the Gaussian energy on $B_{\varepsilon_j}(P)$ at time $t$ with pole $(P,t+\varepsilon_j^2)$. The mean value inequality in \cite[Theorem~4.4]{NguyenWang2020} applies since its proof uses only the energy identity, the chain rule and nonpositive discrepancy. For $r\gg\varepsilon_j$ we apply it with this pole and radius $r/4$ first to $1$ and then to $(\xi^2+\varepsilon_j^2)^{1/2}$. The latter is admissible by convexity and $M_j\ge0$. Since $\xi(P)^2\le2(\xi^2+\varepsilon_j^2)$ on $B_{\varepsilon_j}(P)$ and $\iint_{C_r}e_j\le Cr^4$, we obtain
\[
 \iint_{C_r}e_j\ge c_Ir^4,\qquad |\xi(P)|\le C_I(r\sqrt{H_j(r)}+\varepsilon_j).
\]
On any compact set disjoint from the support of the limiting spacetime energy measure, the first estimate implies $v_j\notin I$ for all large $j$. The second bound confines $\{v_j\in I\}\cap C_{r/2}$ to a slab. At $r=r_0$ all centers with $v_j\in I$ have $|\xi|=o(1)$. The regions above and below the slab in $C_{r_0/2}$ are connected, have uniformly positive spacetime volume and are disjoint from $\{v_j\in I\}$. Hence, by the local $L^1$ convergence of the phase in spacetime, $v_j>\max I$ above the slab and $v_j<\min I$ below it.

Assume that the same bounds on $v_j$ above and below the slab hold at scale $r$ about a point where $v_j\in I$. We claim that there are $\theta\in(0,1/8)$, $K<\infty$ and $h_0>0$ with the following property. If $K(\varepsilon_j/r)^2<H_j(r)\le h_0$, we can change the plane by an angle of at most $C\sqrt{H_j(r)}$ and a displacement of at most $Cr\sqrt{H_j(r)}$ at the center so that $H_j(\theta r)\le\theta H_j(r)$ relative to the new plane. Suppose, on the contrary, that for a fixed sufficiently small $\theta$ no such $K,h_0$ exist. Rescale $C_r$ to $C_1$ and write $\varepsilon_j$ for the new thickness $\varepsilon_j/r$. We obtain a sequence with $d_j^2=H_j(1)\downarrow0$ and $\varepsilon_j/d_j\to0$.

We now take $\xi,Y,n$ relative to the plane at scale one. In $C_{1/2}$ it follows from the slab bound and $\iint F(v_j)=O(\varepsilon_j)$ that $G(v_j)\to\sigma\mathbf1_{\{\xi>0\}}$ in local $L^1$. Every weak limit of the energy measures in spacetime is supported on $\xi=0$ since $H_j(1)\to0$. As in the proof of \eqref{eq:backward-outward}, we deduce from \eqref{eq:upper-flux} that $\limsup_j\iint\chi e_j\le\sigma\iint_{\xi<0}|D\chi|$ for $0\le\chi\in C_c^1(C_{1/2})$, since the vertical gradient term is $O(\varepsilon_j)$ by \eqref{eq:column-estimates}. Take $\chi=\phi(Y,t)\eta(\xi/a)$ with $\eta$ a smooth cutoff equal to one near zero and nondecreasing on the negative half-line. Letting $a\downarrow0$, we see that the limiting measure is bounded above by $\sigma\mathcal H^2\lfloor\{\xi=0\}\otimes dt$. The reverse bound follows from $e_j\ge\partial_nG(v_j)$.

Since $e_j$ and $\partial_n G(v_j)$ have the same weak limit, $\iint D_j=o(1)$ on inner cylinders. Testing \eqref{eq:relative-entropy} with a smooth compactly supported spacetime cutoff $\chi^2$, we obtain by Young's inequality $\iint\chi^2\varepsilon_j f_j^2\le C_\chi\iint_{\operatorname{supp}\chi}D_j=o(1)$. As in \cite{NguyenWang2020}, we estimate the tangential derivatives by testing $\partial_t e_j=-\operatorname{div}\operatorname{div}M_j-\varepsilon_j f_j^2$ with $\xi^2\chi^2$. Since $T_j:=\varepsilon_j|D_Yv_j|^2\le n\cdot M_j n$ and $|M_jn|^2\le e_j(n\cdot M_jn)$, Young's inequality gives
\begin{equation}\label{eq:tangential-energy}
 \iint\chi^2(T_j+\xi^2\varepsilon_j f_j^2)\le C_\chi\iint_{\operatorname{supp}\chi}\xi^2 e_j\le C_\chi d_j^2.
\end{equation}
In $C_{1/2}$ the height bound confines $\{v_j\in I\}$ to $|\xi|\le C_0d_j$. Outside this slab $w=1-|v_j|$ satisfies $(\partial_t-\Delta+\mu/\varepsilon_j^2)w\le0$ for some $\mu>0$. We use the spatial barriers in the proof of \eqref{eq:well-ball} at scale $\varepsilon_j$ and add $2e^{-\mu(t-t_-)/\varepsilon_j^2}$ to dominate $w$ at the initial time $t=t_-$. By comparison, on smaller cylinders we have
\[
 1-|v_j|\le C\exp[-k(|\xi|-C_0d_j)/\varepsilon_j]+C e^{-k/\varepsilon_j}.
\]

Set $s=\xi/d_j$ and $b_j(s,Y,t)=G(v_j(d_js,Y,t))/\sigma$. The sequence $(b_j)$ is bounded in $BV_{\rm loc}$ in the variables $(s,Y,t)$. Indeed, $\int|\partial_s b_j|$ is bounded by the energy, while Cauchy's inequality and \eqref{eq:tangential-energy} give $\int|D_Yb_j|\le C d_j^{-1}(\iint T_j)^{1/2}\le C$. Since $0\le b_j\le1$ and $\partial_t b_j\le0$, the variation in time is bounded as well. The negative variation in $s$ is at most $\sigma^{-1}\iint D_j=o(1)$, and for $0<a<1/2$ the measure of $\{a<b_j<1-a\}$ is at most $C_a\varepsilon_j/d_j$. Thus each local $L^1$ limit is $\{0,1\}$-valued and nondecreasing in $s$. By the exponential estimate the limit is zero for $s<-C_0$ and one for $s>C_0$. Hence along a subsequence $b_j\to\mathbf1_{\{s>h(Y,t)\}}$ in local $L^1$, with $|h|\le C_0$.

Between two fixed planes $\xi=\pm a$ in an inner cylinder, the exponential estimate and Modica's inequality give, locally uniformly in $(Y,t)$,
\[
 \int_{|s|>2C_0}(1+s^2)e_j\,d\xi+\int_{|s|>2C_0}|b_j-\mathbf1_{\{s>0\}}|\,ds=o(1).
\]
It follows that $\iint(1+s^2)D_j=o(1)$, since $\iint D_j=o(1)$ on $|s|\le2C_0$ and $D_j\le2e_j$ on $|s|>2C_0$. We may therefore replace $e_j\,d\xi$ by $\partial_\xi G(v_j)\,d\xi=\sigma\partial_s b_j\,ds$ in the next two integrals. Using the local $L^1$ convergence of $b_j$ on bounded $s$-intervals and the tail bounds, we integrate by parts in $s$ to obtain, for every affine $\ell$,
\[
 \int s e_j\,d\xi\longrightarrow\sigma h,\qquad
 \int(s-\ell(Y))^2e_j\,d\xi\longrightarrow\sigma(h-\ell)^2
 \quad\text{in }L^1_{\rm loc}(Y,t).
\]

To find the equation for $h$, we test the energy identity for $e_j$ with $s\phi(Y,t)$, where $\phi$ is smooth and compactly supported. We include a cutoff in the normal direction, equal to one near the plane and supported between the fixed faces. The terms containing derivatives of the cutoff tend to zero by exponential decay. By \eqref{eq:tangential-energy}, the contribution of $\varepsilon_j D_Yv_j\otimes D_Yv_j$ is $O(d_j)$. Combining the same estimate with $\iint\varepsilon_j f_j^2=o(1)$, we get $\iint |s|\varepsilon_j f_j^2=o(1)$ by Cauchy's inequality. In the mixed terms we may replace $\varepsilon_j\partial_n v_j D_Yv_j$ by $D_YG(v_j)$, since the $L^1$ norm of their difference is at most $(2\iint T_j\iint D_j)^{1/2}=o(d_j)$. Integrating by parts in $Y$ and passing to the limit, we obtain $2\sigma\int h\Delta_Y\phi$ from the two mixed derivatives and $\sigma\int h(\partial_t\phi-\Delta_Y\phi)$ from $e_j \mathrm{Id}$ and the time derivative. Hence $(\partial_t-\Delta_Y)h=0$.

Interior estimates for the heat equation and Taylor's formula give $|h-\ell|\le C\theta^2$ on the cylinder of radius $\theta$, where $\ell(Y)=h(0,0)+D_Yh(0,0)\cdot Y$. By the strong convergence of the second moment, the excess at scale $\theta$ relative to $\xi=d_j\ell(Y)$ is at most $(C\theta^2+o(1))d_j^2$. This contradicts our assumption if $C\theta^2<\theta/2$. For $h_0$ sufficiently small in terms of $\theta$, the two points at distance $\theta r/4$ from the center along the new normal lie on opposite sides of both slabs. At the point on the positive side we have $v_j>\max I$, and at the other point $v_j<\min I$. Since each side of the new slab in $C_{\theta r/2}$ is connected and disjoint from $\{v_j\in I\}$ by the height bound, the inequalities persist at scale $\theta r$.

Returning to the original scale, we repeat the argument at each center with $v_j\in I$ for the radii $r_k=\theta^kr_0$ until the first radius $s_j$ with $H_j(s_j)\le K(\varepsilon_j/s_j)^2$. Since $H_j(r_k)\le\theta^k H_j(r_0)$ at each step, the iteration terminates and the sum of the angles between successive planes is $O(\sqrt{H_j(r_0)})=o(1)$. If $s_j<r_0$, the preceding step gives $s_j/\varepsilon_j>\theta\sqrt{K/H_j(r_0)}\to\infty$, and $r_0/\varepsilon_j\to\infty$ as well.

If the normals do not converge uniformly, choose points in a fixed compact subcylinder where $v_j\in I$ and the angle between $Dv_j$ and $n$ stays bounded away from zero. Center the iteration at these points. At the stopping radius $s_j$, the height estimate implies that $\{v_j\in I\}\cap C_{s_j/2}$ lies within $C_I\varepsilon_j$ of the last plane. In the original variables a subsequence of the corresponding translates of $u$ converges in $C^2_{\rm loc}$ to a solution $U$. Since $s_j/\varepsilon_j\to\infty$ and the normals to the last planes converge to $n$, the bounds on either side of the slab imply $U\ge\max I$ for $n\cdot P>C$ and $U\le\min I$ for $n\cdot P<-C$. By \eqref{eq:well-ball}, $U\to\pm1$ uniformly as $n\cdot P\to\pm\infty$. The one-dimensional symmetry result recalled in Section~\ref{sec:prelim} now implies that $U(P)=\phi(n\cdot P)$ with $\phi'>0$. In particular $DU(0)$ is a positive multiple of $n$, contrary to the choice of the points.
\end{proof}

Suppose the tangent flow along $\varepsilon_j\downarrow0$ is a vertical plane $\Pi$ of multiplicity one. To apply Lemma~\ref{lem:unit-diffuse} at the origin we need convergence past $t=0$. Set $v_j=v_{\varepsilon_j}$ and orient $n$ toward the positive phase. At $t=-1$ we have $\int\phi D_j\to0$ for $\phi=e^{-\sqrt{1+|P|^2}}$ by convergence of the energy and phase and the quadratic mass bound. Testing \eqref{eq:relative-entropy} with $\phi$ and using $|D\phi|\le\phi$ gives
\[
 \frac{d}{dt}\int\phi D_j+\tfrac12\int\phi\varepsilon_j|\partial_t v_j|^2
 \le\int\phi D_j .
\]
Gronwall's inequality gives $\sup_{-1\le t\le1}\int\phi D_j+\int_{-1}^1\!\int\phi\varepsilon_j|\partial_t v_j|^2=o(1)$. Since $|\partial_tG(v_j)|^2\le2e_j\varepsilon_j|\partial_t v_j|^2$, Cauchy's inequality and the local mass bound imply $\partial_tG(v_j)\to0$ in $L^1$ on compact subsets of $\R^3\times[-1,1]$. Integrating from $t=-1$, we obtain $G(v_j)\to\sigma\mathbf1_{\{n\cdot P>0\}}$ in $L^1_{\rm loc}$ uniformly on $[-1,1]$. Since $e_j=D_j+\partial_nG(v_j)$, the energy measures converge to $\sigma\mathcal H^2\lfloor\Pi$ throughout this interval. At the spacetime origin the unit normal is $Du(0)/|Du(0)|$ at every scale. Thus $Du(0)\perp\Pi$ by Lemma~\ref{lem:unit-diffuse}. Since $e_z$ is tangent to $\Pi$, this contradicts $u_z(0)>0$.

\section{The shrinking cylinder and radial waves}\label{sec:circular}

\begin{proposition}\label{prop:circle-reflect}
If a tangent flow at infinity is the shrinking circular cylinder, then $u$ is rotationally symmetric about a vertical line.
\end{proposition}
\begin{proof}
By Proposition~\ref{prop:backward-list} every tangent flow at infinity is this cylinder. It follows from phase convergence and the local energy lower bound in the proof of Lemma~\ref{lem:unit-diffuse} that for $t<0$, $v_\varepsilon$ converges locally uniformly to $1$ inside the cylinder and $-1$ outside. For $0<d<1$, the circle $|X|=1$, $z=0$ lies inside the cylinder at time $-(1+d)/2$ and outside at time $-(1-d)/2$. Hence, for $s$ in a fixed compact subset of $(-1,1)$ and $\varepsilon$ sufficiently small, monotonicity in $z$ implies $c(1-d)/2\le\varepsilon^2\gamma^s(X/\varepsilon)\le c(1+d)/2$ on $|X|=1$. Letting $\varepsilon\to0$ and then $d\downarrow0$, we obtain $\gamma^s(X)=(c/2)|X|^2+o(|X|^2)$ uniformly in direction and in $s$ on the given compact set. Thus $\{u\ge s,\ z\le Z\}$ is compact for every $s\in(-1,1)$ and $Z\in\R$.

Dilate space by $c$ so that the speed is one. For the rest of this proof, write $F$ for $c^{-2}F$ and normalize the corresponding profile $g$ by $\int_{\R}t(g')^2\,dt=0$, with $\sigma=\int_\R(g')^2\,dt$. Fix a compact subinterval $I$ of $(-1,1)$ containing $0$ and $g(0)$, with endpoints so close to $\pm1$ that $F''>0$ on $[-1,1]\setminus I$ and \eqref{eq:well-ball} applies on cubes where $u\notin I$.

By the asymptotics of $\gamma^s$, $|X|/\sqrt{2z}\to1$ uniformly on $\{u\in I\}$ as $z\to\infty$. We claim that the normals to the level sets converge uniformly to the inward radial directions. Otherwise choose a sequence along which the angle stays bounded away from zero and $X/|X|$ converges. Rescale the translating flow by $|X|^{-1}$. The rescaled points $(X/|X|,0)$ at times $-z/|X|^2\to-1/2$ approach the cylinder. Since the cylinder is smooth, we may dilate parabolically once more about these points. By a diagonal argument we choose the dilation factors tending to infinity but $o(|X|)$, so that the interface thickness tends to zero and the energy and phase converge in spacetime to those of the tangent plane. By Lemma~\ref{lem:unit-diffuse} the angle must then tend to zero, a contradiction.

Let $A$ be the second fundamental form of $\Gamma=\{u=g(0)\}$ oriented by $\nu=Du/|Du|$. On any oriented surface write $H$ for the tangential divergence of its unit normal and $\nu_z=\nu\cdot e_z$. To estimate the error in the translator equation $H+\nu_z=0$, we first prove that $|A|\le C/|X|$ at infinity. Otherwise $r_j|A|(X_j,z_j)\to\infty$ at points of $\Gamma$, where $r_j=|X_j|$. On the compact part of $\Gamma$ over $r_j/2\le |X|\le2r_j$, maximize $d|A|$, where $d$ is the horizontal distance to the boundary of the annulus. At a maximum point put $d_j=d$ and $\rho=|A|$. Then $d_j\rho\to\infty$ and $|A|\le2\rho$ within horizontal distance $d_j/2$ of the selected point. The same bound holds on every vertical translate. At the selected points $\nu$ approaches the inward radial direction $(-X/|X|,0)$, so $u_z=|Du|\nu_z\to0$. By Lemma~\ref{lem:stationary}, a subsequence of the translates of $\Gamma$ centered at the selected points converges locally in $C^2$ to a plane. In particular, $\rho\to0$.

Use Fermi coordinates $(Y,t)$ about $\Gamma$, with signed distance $t$ increasing along $\nu$. Set $M=L\log(1/\rho)$, with $L$ to be chosen. At any point of $\Gamma$ within horizontal distance $d_j/4$ of the selected point, write $\Gamma$ locally as a graph $P(Y)$ over its tangent plane. By the curvature bound the slope is $O(\rho M)$ on $|Y|\le8M$. Since $d_j\rho\to\infty$ and $\rho M\to0$, the differential of $(Y,t)\mapsto P(Y)+t\nu(P(Y))$ differs by $O(\rho M)$ from the fixed orthonormal frame for $|t|\le4M$. Differentiating \eqref{eq:wave} twice and using the boundedness of $F'',F'''$, we obtain uniform $W^{4,p}$ bounds on unit balls. Since $|Du|$ is bounded away from zero on $\Gamma$, $A$ is uniformly bounded in $C^{1,1/2}$. By interpolation, $\|A\|_{C^\alpha}\le C\rho^{1-\alpha}$ and $\|D_\Gamma A\|_{C^\alpha}\le C\rho^{(1-2\alpha)/3}$ on unit disks in the $Y$-plane for $0<\alpha<1/20$.

Write $q=g'$ and $\psi=u-g(t)$. By convergence of the normals and Lemma~\ref{lem:stationary}, $\partial_t u$ has a uniform positive lower bound wherever $u\in I$ in this box. Thus each normal segment meets the levels $\min I$ and $\max I$ within a bounded distance of $\Gamma$. For $|Y|\le2M$ and $C\le|t|\le2M$ with $C$ large, a ball of radius comparable to $|t|$ lies in $\{u>\max I\}$ if $t>0$ and in $\{u<\min I\}$ if $t<0$. By \eqref{eq:well-ball} and interior elliptic estimates, $u$ approaches the corresponding well exponentially in $|t|$. Choose $\omega>0$ smaller than this decay rate and the two numbers $\sqrt{F''(\pm1)}$. Let $\|\cdot\|_{k,\alpha;\omega}$ be the supremum of the $C^{k,\alpha}$ norms on unit $(Y,t)$ balls, weighted by $e^{\omega|t|}$ at their centers. By exponential decay and convergence to $g$ on bounded normal intervals, $\|\psi\|_{2,\alpha;\omega}=o(1)$ on $|Y|\le2M$, $|t|\le2M$, uniformly in the center.

Since $q$ spans the kernel of $-\partial_{tt}+F''(g)$ on $L^2(\R)$, we first prove a linear estimate on $q^\perp$. Freezing the tangential metric and drift at the center in orthonormal coordinates, we obtain $L_g=\Delta_Y+b\cdot D_Y+\partial_{tt}-F''(g)$, where $b$ is the tangential projection of $e_z$ at the center. For functions of finite weighted norm, compactly supported in $Y$ and orthogonal to $q$ in $L^2(\R,dt)$ at every $Y$, we have
\[
 \|w\|_{2,\alpha;\omega}\le C\|L_gw\|_{0,\alpha;\omega}.
\]
As in \cite{PacardRitore2003}, the positivity of $q$ and the limits $F''(g(t))\to F''(\pm1)>0$ give a spectral gap on $q^\perp$. At a maximum of $\int w(Y,t)^2\,dt$ in $Y$, the tangential terms in $\int wL_gw\,dt$ have a nonpositive sum. Integrating by parts in $t$, we obtain $\sup_Y\|w(Y,\cdot)\|_2\le C\sup_Y\|L_gw(Y,\cdot)\|_2$. Interior elliptic estimates then bound $\sup|w|$ by $C\|L_gw\|_{0,\alpha;\omega}$. For large $|t|$ we compare $\pm w$ with a multiple of $e^{-\omega|t|}$. The desired bound now follows from the Schauder estimates on unit balls, uniformly for $|b|\le1$.

Let $\chi(t)$ equal one on $|t|\le M$ and zero on $|t|\ge2M$, with uniformly bounded derivatives through order three. Put $w=Q(\chi\psi)$, where $Q$ is the orthogonal projection onto $q^\perp$. Since $\psi(Y,0)=0$, we have $\chi\psi=w-w(Y,0)q/q(0)$. Both $Q$ and the map $w\mapsto\chi\psi$ are bounded in the weighted norms since $q$ and its derivatives decay faster than $e^{-\omega|t|}$. In Fermi coordinates, $\Delta+\partial_z$ takes the form $\partial_{tt}+(H_t+\nu_z)\partial_t+\Delta_{\Gamma_t}+(e_z)^\top\cdot D_{\Gamma_t}$, where $\Gamma_t$ is the surface at signed distance $t$, and $H_t=\Delta t$ is its mean curvature. After multiplication by the cutoff, the terms independent of $\psi$ are $-\chi(H_0+\nu_z)q-\chi(H_t-H_0)q$. In the first term $Q(\chi q)=Q((\chi-1)q)$ is exponentially small in $M$ in the weighted norm, as are the terms containing derivatives of $\chi$. Since $H_t-H_0=-t|A|^2+O(t^2\rho^3)$ for parallel surfaces, the second term is bounded by $C\|A\|_\infty\|A\|_{C^\alpha}$ in the same norm.

The tangential coefficients differ from the frozen ones by $o(1)$ in $C^\alpha$ on these unit coordinate balls since $\rho M+M\|D_\Gamma A\|_{C^\alpha}=o(1)$. Also $H_t+\nu_z=o(1)$ in these norms. The nonlinear remainder is $\psi\int_0^1[F''(g+a\psi)-F''(g)]\,da$. The integral tends uniformly to zero and has a uniform Lipschitz bound, so it tends to zero in $C^\alpha$.

To apply the estimate for $L_g$, we multiply $w$ by $e^{-\kappa\sqrt{1+|Y|^2}}$ times a fixed smooth cutoff in $Y/M$, equal to one on $|Y|\le M$ and zero on $|Y|\ge2M$. Both this multiplier and $L_g$ commute with $Q$. Differentiating the exponential contributes at most $C\kappa$ times the weighted $C^{2,\alpha}$ norm of the product, up to terms involving derivatives of the cutoff. On the support of these derivatives the exponential is at most $e^{-\kappa M}$. Choose $\kappa$ small to absorb the term from the exponential and then $L$ large so that the cutoff errors in $Y$ and $t$ are both $O(\rho^4)$. Since the norm of $\chi\psi$ is controlled by that of $w$, we can also absorb the terms with $o(1)$ coefficients. The multiplier is bounded below on the central unit disk. At $t=0$ the tangential derivatives of $\psi(Y,0)$ vanish, so \eqref{eq:wave} reduces to $(H_0+\nu_z)(q(0)+\psi_t)=-\psi_{tt}$. Since $q(0)>0$, we obtain on that disk
\[
 \|\chi\psi\|_{2,\alpha;\omega}+\|H_0+\nu_z\|_{C^\alpha}
 \le C\|A\|_\infty\|A\|_{C^\alpha}+C\rho^4
 \le C\rho^{2-\alpha},
\]
where the curvature norms are taken over the tangential disk of radius $2M$.

Rescale the translating surfaces $\Gamma+s e_z$ about the selected point by $\rho$ in space and $\rho^2$ in time. By the preceding estimate and $|A|\le2\rho$, the rescaled normal speed is $\nu_z/\rho=O(1)$. With both the slope and the normal speed bounded, we may pass to a subsequence and write the translating surface as a graph $v(y,\tau)$ on a fixed parabolic cylinder over the vertical plane perpendicular to the limiting radial normal, with $|D_y^2v|+|v_\tau|\le C$. Consider two points on the graph at parabolic distance $d=|y-y'|+|\tau-\tau'|^{1/2}$. In the original variables their spatial distance is at most $Cd/\rho$ and the time difference is at most $d^2/\rho^2$. Since the surface translates at unit speed, the corresponding points on $\Gamma$ are at most $C(d/\rho+d^2/\rho^2)$ apart. When $d/\rho$ is sufficiently small, the spatial $C^\alpha$ estimate bounds the difference in $(H_0+\nu_z)/\rho$ by $C\rho^{1-2\alpha}d^\alpha$. For larger distances we use $|(H_0+\nu_z)/\rho|\le C\rho^{1-\alpha}$. Thus
\[
 \big\|(H_0+\nu_z)/\rho\big\|_{C^{\alpha,\alpha/2}}\le C\rho^{1-2\alpha}=o(1).
\]
Taking spatial difference quotients with step $|\tau-\tau'|^{1/2}$ and using the bounds on $D_y^2v,v_\tau$, we obtain $|D_yv(y,\tau)-D_yv(y,\tau')|\le C|\tau-\tau'|^{1/2}$ on an inner disk. Thus the coefficients of the graphical mean curvature equation and the factor $\sqrt{1+|D_yv|^2}$ multiplying $(H_0+\nu_z)/\rho$ are parabolically H\"older continuous. By the interior estimates in \cite{Lieberman1996}, $v$ is uniformly bounded in $C^{2+\alpha,1+\alpha/2}$. Hence on a smaller cylinder about the selected point a subsequence converges together with its first two spatial derivatives and its time derivative. Since $r_j\rho\to\infty$, the horizontal directions $X/|X|$ vary by $o(1)$ in this cylinder, so the normals converge uniformly to the same vector. The limit is a plane, contradicting $|A|=1$ at the rescaled center.

With $|A|\le C/r$ on annuli of horizontal radius $r$, take $\rho=C/r$ in the preceding estimates. The Fermi coordinates are available since $M=L\log(r/C)=o(r)$, and on compact subannuli the rescaled graphs are defined on parabolic cylinders of fixed radius. Thus $\|\chi\psi\|_{2,\alpha;\omega}+\|H_0+\nu_z\|_{C^\alpha}\le Cr^{-2+\alpha}$ on unit charts. Under parabolic rescaling about the spacetime origin, the translating surfaces converge locally in $C^{2,1}$ to the shrinking cylinder for negative times, with uniform interior $C^{2+\alpha,1+\alpha/2}$ bounds after decreasing $\alpha$.

A fixed horizontal translation can change $|X|/\sqrt z$ by a term of order $z^{-1/2}$. To determine the center we need a smaller error. We consider the normal graph over $\Gamma$ of height
\[
 h(P)=-\frac1\sigma\int_{\R}\bigl(u(P+t\nu(P))-g(t)\bigr)q(t)\,dt,\qquad P\in\Gamma.
\]
The profile estimate and exponential decay of $q$ give $\|h\|_{C^{2,\alpha}(B_1)}\le Cr^{-2+\alpha}$. Indeed the tangential $C^{2,\alpha}$ norm of $u(P+t\nu(P))$ grows at most polynomially in $|t|$, so for large $L$ the contribution of $|t|>M$ to $h$ is $O(r^{-4})$ in this norm.

Following \cite{NguyenWang2024}, we multiply the equation for $\chi\psi$ by $q$ and integrate in $t$. The term from linearization in the normal direction integrates to zero since $q''=F''(g)q$. Removing $\chi$ introduces an error of $O(r^{-4})$. In the tangential $C^\alpha$ norm the formula for parallel surfaces gives $H_t-H_0=-t|A|^2+O(t^2r^{-3+\alpha})$. The integral of the linear term against $q^2$ vanishes by the normalization of $g$. Since $D_\Gamma(P+t\nu)=I+tD_\Gamma\nu$, the bounds on $A$ and $D_\Gamma A$ imply that the tangential coefficients at $t$ and $0$ differ by $O(|t|r^{-(1-2\alpha)/3})$ in $C^\alpha$. Thus replacing the coefficients at $t$ by those at $0$ in the tangential operator acting on $\chi\psi$ introduces an error of $O(r^{-7/3+5\alpha/3})=O(r^{-9/4})$ after integration against $q$. The projections of $(H_t+\nu_z)\psi_t$ and the nonlinear remainder are $O(r^{-4+2\alpha})$ in tangential $C^\alpha$. Indeed, at fixed $t$ the derivative of $F'(g+a)-F'(g)-F''(g)a$ in $a$ is bounded by $\|F'''\|_\infty|a|$.

We can now pass the tangential derivatives under the integral defining $h$ to obtain $H_0+\nu_z-\Delta_\Gamma h-(e_z)^\top\cdot D_\Gamma h=O(r^{-9/4})$ in $C^\alpha$ on unit charts. For the normal graph $P\mapsto P+h(P)\nu(P)$, the linear term in $H+\nu_z$ is $-\Delta_\Gamma h-(e_z)^\top\cdot D_\Gamma h-|A|^2h$. Since $A$ is uniformly bounded in $C^{1,\alpha}$, the Taylor remainder is $O(r^{-4+2\alpha})$, as is $|A|^2h$. Hence on unit charts of the normal graph,
\begin{equation}\label{eq:circle-defect}
 \|H+\nu_z\|_{C^\alpha(B_1)}\le C r^{-9/4}.
\end{equation}

Fix a point in the horizontal plane. For large $z$, $u>\max I$ above this point and $u<\min I$ sufficiently far along every horizontal ray from it. By the convergence of the normals, the radial derivative is negative wherever $u\in I$. Hence each ray meets each level $s\in I$ exactly once. The small $C^1$ displacement of $\Gamma$ preserves this radial parametrization. Write $r=R(\theta,z)$ for the radius of the normal graph of $h$, measured from the origin. Put $U=z^{-1/2}R-\sqrt2$. On $Z\le z\le2Z$ we use the norm in \cite{SunWang2025}, which is equivalent to the sum of the $C^\alpha$ norms of
\[
 U,\quad U_\theta,\quad U_{\theta\theta},\quad ZU_z,\quad \sqrt Z U_{\theta z},\quad ZU_{zz}
\]
in the distance $d_{\mathbb S^1}(\theta,\theta')+Z^{-1/2}|z-z'|$. Denote this norm by $E_U(Z)$ and the corresponding zeroth-order norm by $\|\cdot\|_{C^\alpha_\star;Z}$.

First consider the radius $R_\Gamma$ of $\Gamma$. With $r_0=\sqrt Z$, the radius of the rescaled translating surface is $r_0^{-1}R_\Gamma(\theta,r_0\zeta-r_0^2t)$. By convergence to the shrinking cylinder, $\sqrt z\,\partial_z R_\Gamma\to1/\sqrt2$ and $R_\Gamma/(2\sqrt z)\to1/\sqrt2$. For the first limit we differentiate the rescaled radius in time. Hence $z\partial_z(z^{-1/2}R_\Gamma)\to0$. For the other derivatives we use spatial $C^2$ convergence and interpolate with the uniform parabolic H\"older bound, decreasing $\alpha$ if necessary. To compare the two radii, recall that $|\nu\cdot(X/|X|,0)|\ge1/2$ and $\Gamma$ has uniform $C^{3,\alpha}$ bounds. By the implicit function theorem, $\|R-R_\Gamma\|_{C^{2,\alpha}}\le C\|h\|_{C^{2,\alpha}}\le Cr_0^{-2+\alpha}$ on unit charts in $(r_0\theta,z)$. In the norm above we lose at most a factor $r_0^2$ for the derivatives and $r_0^\alpha$ for the H\"older seminorm. After division by $\sqrt z$, the error is $O(r_0^{-1+2\alpha})$. Hence $E_U(Z)=o(1)$.

Let $S$ be the circle of radius $\sqrt2$ and set $T_S=\partial_{zz}+\partial_z+z^{-1}(\tfrac12\partial_{\theta\theta}+1)$. On the graph of $h$, set $D=H+\nu_z$ with the outward normal. Under a compactly supported radial variation $\sqrt z\,v$, the first variation of the weighted area $\int e^z\,dA$ is $\int e^zR\sqrt z\,vD\,d\theta\,dz$. Relative to $e^z\sqrt{2z}\,d\theta\,dz$, the Euler--Lagrange operator is $RD/\sqrt2$. Applying the expansion in \cite[(3.6), (3.24)]{SunWang2025} with graph function $U$, we obtain
\[
 Z\|T_SU\|_{C^\alpha_\star;Z}\le C\bigl(Z^{-1}+E_U(Z)^2+\sqrt Z\|D\|_{C^\alpha_\star;Z}\bigr)
 \le C\bigl(Z^{-3/5}+E_U(Z)^2\bigr).
\]
For the second inequality, note that the distance on the graph is at most $C\sqrt Z$ times the distance used in the norm. Thus \eqref{eq:circle-defect} gives $\|D\|_{C^\alpha_\star;Z}\le CZ^{-9/8+\alpha/2}$, and $\alpha<1/20$.

We first seek the bound $E_U(Z)=O(Z^{-3/10})$ so that the quadratic error is $O(Z^{-3/5})$, smaller than the term of order $Z^{-1/2}$ due to horizontal translation. Let $W(\theta,z)$ be $2\pi$-periodic in $\theta$. Suppose $E_W(Z)=o(1)$ and
\[
 Z\|T_SW\|_{C^\alpha_\star;Z}\le o(1)E_W(Z)+CZ^{-p},
\]
where $p=3/10$, or $p=3/5$ if the first harmonics of $W$ vanish. We claim that $E_W(Z)=O(Z^{-p})$. If not, fix $Z_0$ large and let $N_j\to\infty$. The supremum of $\min(Z,N_j)^p E_W(Z)$ over $Z\ge Z_0$ tends to infinity. Choose $Z_j\ge Z_0$ where this quantity is at least half its supremum. Then $Z_j\to\infty$, $Z_j^p E_W(Z_j)\to\infty$ and $E_W(tZ_j)/E_W(Z_j)\le2\max(1,t^{-p})$ whenever $tZ_j\ge Z_0$. By the bounds on $W_\theta,zW_z$, a subsequence of $W(\theta,Z_jt)/E_W(Z_j)$ converges locally uniformly to a function $V$ for $t>0$. On compact subintervals of $t>0$, $tZ_j\|T_SW\|_{C^\alpha_\star;tZ_j}/E_W(Z_j)\to0$ uniformly. If $V\equiv0$, the interior estimate in \cite[Lemma~3.17]{SunWang2025} at scale $Z_j/3$ would imply that the norm of $W/E_W(Z_j)$ on $[Z_j,2Z_j]$ tends to zero, whereas it is one. Since the coefficient of the second derivative in $t$ is $t/Z_j$, this term tends to zero in distributions. The limit satisfies
\[
 tV_t+\tfrac12 V_{\theta\theta}+V=0,\qquad |V|\le2\max(1,t^{-p}).
\]
The Fourier coefficients of order $k$ are multiples of $t^{k^2/2-1}$. The bound at infinity excludes $k\ge2$ and the bound at zero excludes $k=0$. For $p=3/10$ the latter bound also excludes $k=1$. For $p=3/5$ the first harmonics vanish by the assumption on $W$ and local uniform convergence. This contradicts $V\not\equiv0$.

For $W=U$ the claim gives $E_U(Z)=O(Z^{-3/10})$ and hence $Z\|T_SU\|_{C^\alpha_\star;Z}=O(Z^{-3/5})$. Remove the first harmonics of $U$ and denote the remaining sum by $W$. Since $T_S$ commutes with Fourier projection, the claim applies to $W$ with $p=3/5$, so $E_W(Z)=O(Z^{-3/5})$. Each first harmonic coefficient $a$ of $U$ satisfies $a''+a'+a/(2z)=O(z^{-8/5})$ and $za'=o(1)$. Hence $(\sqrt z(a+a'))'=O(z^{-11/10})$. Integrating and using the estimate on $a'$, we see that $\sqrt z\,a$ has a limit with error $O(z^{-1/10})$. Taking the limits for the cosine and sine coefficients as the two components of $X_0\in\R^2$, we have
\[
 R(\theta,z)=\sqrt{2z}+X_0\cdot(\cos\theta,\sin\theta)+O(z^{-1/10})
 \qquad\text{in }C^1(\mathbb S^1).
\]

Write $e_r=(\cos\theta,\sin\theta)$ and $e_\theta=\partial_\theta e_r$. On the normal graph of $h$ the rotation field $K(P)=e_z\times(P-(X_0,0))$ has scalar product $X_0\cdot e_\theta-R_\theta(1-X_0\cdot e_r/R)=o(1)$ with the normal $e_r-(R_\theta/R)e_\theta-R_z e_z$, by the $C^1$ expansion of $R$. For $s\in I$ the normal height of $\{u=s\}$ over $\Gamma$ is $g^{-1}(s)+O_I(r^{-2+\alpha})$ in $C^1$ on unit charts. At the points over $P\in\Gamma$, the normal $\nu_s=Du/|Du|$ and the unit normal to the graph of $h$ pointing toward increasing $u$ both differ from $\nu(P)$ by $O_I(r^{-2+\alpha})$. Since $K(P+t\nu)\cdot\nu=K(P)\cdot\nu$ and $|K|=O(r)$, we get $K\cdot\nu_s=o(1)$. In polar coordinates about $X_0$ with radial unit vector $e_r$, the radius $R_s(\theta,z)$ of the level set $\{u=s\}$ satisfies $\partial_\theta R_s=-K\cdot\nu_s/(\nu_s\cdot e_r)=o(1)$ uniformly in $\theta$ and $s\in I$.

Take $X_0$ as the horizontal origin and choose the positive $x$-axis in any direction. Measure $\theta$ from this axis and write $X^\lambda=(2\lambda-x,y)$ for $x>\lambda>0$. For large $z$, if $u(X^\lambda,z)<s<u(X,z)$ for some $s\in I$, $X$ lies inside the curve $r=R_s(\theta,z)$ and $X^\lambda$ outside. Thus $\min R_s\le |X^\lambda|<|X|\le\max R_s$, and both radii are comparable to $\sqrt{2z}$. The angle between $X$ and $X^\lambda$ is at most $C|X-X^\lambda|/\sqrt z$, so by the estimate on the angular derivative,
\[
 2\lambda|X-X^\lambda|=|X|^2-|X^\lambda|^2
 \le R_s(\arg X,z)^2-R_s(\arg X^\lambda,z)^2\le o(1)|X-X^\lambda|.
\]
For $\lambda$ bounded away from zero this is impossible above a fixed height $Z$, uniformly for $s\in I$. Hence outside the compact set $\{u\ge\min I,\ z\le Z\}$, $u(X^\lambda,z)<u(X,z)$ is possible only if the open interval between the two values is disjoint from $I$.

For large $\lambda$ the half-space $x>\lambda$ is disjoint from this compact set. Since $F''>0$ on $[-1,1]\setminus I$, the maximum principle gives $u(X^\lambda,z)\ge u(X,z)$ for $x>\lambda$. Suppose the plane stops at $\lambda_*>0$. Unless $u$ is symmetric about $x=\lambda_*$, the strong maximum principle gives strict inequality in $x>\lambda_*$ and Hopf's lemma gives $u_x<0$ on $x=\lambda_*$. As in \cite{Gui2012}, compactness and the comparison outside the compact set then allow us to move the plane farther. But symmetry about $x=\lambda_*$ would imply $2\lambda_*=R_0(0,z)-R_0(\pi,z)=o(1)$, a contradiction. Moving the plane from both sides proves symmetry about $x=0$. Since we fixed $X_0$ before choosing the direction, every vertical plane through $(X_0,0)$ is a plane of symmetry. Undoing the dilation gives the axis $\{c^{-1}X_0\}\times\R$.
\end{proof}

\begin{proof}[Proof of Theorem~\ref{thm:radial-uniqueness}]
We work in $\R^N$, $N\ge2$, without using the classification of tangent flows. Return to the original $F$ and take $g(0)=0$. Place the common center at $0$ and set $r=|X|$, $m=N-2$. For either wave $u$, it follows from $u_z\ge0$ and interior estimates that $u(X,z+h)\to u^\pm(X)$ in $C^2_{\rm loc}$ as $h\to\pm\infty$. For $U=u^\pm$ the radial equation implies $(F(U)-(U')^2/2)'=m(U')^2/r\ge0$ for $r>0$. Since $U'(0)=0$, we have $F(U(0))=\inf_{r\ge0}F(U(r))$.

Now $\sup u^+=\sup u=1$ implies $F(u^+(0))=0$. Since $-1<u(0,0)<1$, we have $u^+(0)=1$ and $u_z\not\equiv0$. Applying the strong maximum principle to $1-u^+$ and $u_z$, we obtain $u^+\equiv1$ and $u_z>0$. We may now apply Lemma~\ref{lem:columns}. Letting $a\to-\infty$ in \eqref{eq:column-estimates}, we find $F(u^-(0))\le |B_R|^{-1}\int_{B_R} F(u^-)\le C/R$. Since $u^-(0)<1$, it follows that $u^-(0)=-1$ and hence $u^-\equiv-1$ by the strong maximum principle.

We next show that at large heights the radial profile is uniformly close to a translate of $g(-r)$. Put
\[
 (J(r),E(r))=\int_\R (u_r,u_z)u_z\,dz
 =\int_{-1}^1(u_r,u_z)(r,\gamma^s(r))\,ds .
\]
Since $u_r(0,z)=0$, we have $J(0)=0$. By the gradient bound, $J^2+E^2\le\sigma^2$. Integrating \eqref{eq:upper-flux} over $B_r\subset\R^{N-1}$ and letting $a\to-\infty$ gives $r^mJ(r)=-c\int_0^r t^mE(t)\,dt<0$ for $r>0$.

By \eqref{eq:column-estimates} on $B_{2t}$, $\int_t^{2t}(E(r)+F(u(r,z)))\,dr\le C$ uniformly in $z$. Let $t_j\to\infty$ with $E(t_j)\to0$. For arbitrary $z_j$, a subsequence of $u(t_j+r,z_j+z)$ converges in $C^2_{\rm loc}(\R^2)$ to a solution $U$ of \eqref{eq:wave}, since $m/(t_j+r)\to0$ locally uniformly. We have $U_z\ge0$ and $U_z(0,\cdot)=0$ by the definition of $E$. Thus $U_z\equiv0$ by the strong maximum principle. Now $U''=F'(U)$ and the integral bound above gives $\int_0^\infty F(U)\,dr\le C$. The constant $F(U)-(U')^2/2$ lies between $0$ and $F(U)$, so it is zero. Since $z_j$ was arbitrary, $u_z(t_j,z)=o(1)$ and $|u_r(t_j,z)|=G'(u(t_j,z))+o(1)$ uniformly in $z$.

For small $\epsilon>0$, $G'$ is bounded away from zero on $I=[-1+\epsilon,1-\epsilon]$. Hence $u_r(t_j,\gamma^s(t_j))$ has the same sign for all $s\in I$ when $j$ is large. A positive sign would imply $J(t_j)\ge2\int_I G'-\sigma+o(1)>0$, contrary to the flux identity. Thus the sign is negative and, letting $\epsilon\downarrow0$, we obtain $J(t_j)\to-\sigma$.

We now show that $J(r)\to-\sigma$ as $r\to\infty$. Since $\int_{r/2}^r E\le C$ for large $r$, we can choose $t\in[r-\sqrt r,r]$ with $E(t)\le C/\sqrt r$. Since $t/r\to1$ and $r^mJ$ decreases, $-\sigma\le J(r)\le(t/r)^mJ(t)\to-\sigma$. It follows from $J^2+E^2\le\sigma^2$ that $E(r)\to0$.

The preceding argument now applies to every sequence of radii tending to infinity. Thus $u_r(r,\gamma^s(r))\to-G'(s)$ and $(\gamma^s)'=-u_r/u_z\to+\infty$ uniformly on each fixed $I$. Choose $R$ so that $(\gamma^s)'\ge1$ on $[R,\infty)$ for all $s\in I$. For $z>\max_{[0,R]\times I}\gamma^s(r)$ there is therefore exactly one radius $a_s(z)$ with $u(a_s(z),z)=s$. As $z\to\infty$, $a_s(z)\to\infty$ uniformly on $I$.

Put $a(z)=a_0(z)$. Integrating $\partial_s a_s=1/u_r(a_s,z)=-1/G'(s)+o(1)$ from $0$ to $s$, we find $a_s(z)=a(z)-g^{-1}(s)+o(1)$, with both errors uniform on $I$. Hence $u(r,z)=g(a(z)-r)+o(1)$ uniformly between the radii at which $u=\pm(1-\epsilon)$. Since each of these two values is attained at only one radius, both functions are within $\epsilon+o(1)$ of $1$ to the left and of $-1$ to the right. Letting $\epsilon\downarrow0$, we obtain
\[
 \sup_{r\ge0}|u(r,z)-g(a(z)-r)|\longrightarrow0 .
\]

For fixed $s$ near $-1$, $\gamma^s(r)\ge r$ for large $r$. Thus $u<s$ throughout $B_{r/4}(X,z)$ if $r\ge C(1+z_+)$, where $z_+=\max\{z,0\}$. Applying \eqref{eq:well-ball} on an inscribed cube and using interior estimates, we obtain $1+u+|Du|+|D^2u|\le Ce^{-\kappa r}$ for some $\kappa>0$.

Translate $u$ and $v$ vertically so that $u(0,0)=v(0,0)=0$. If they differ, $u-v$ changes sign by the strong maximum principle. Set
\[
 W=e^{cz/2}(u-v),\qquad A_\pm(z)=\|W_\pm(\cdot,z)\|_{L^2(\R^{N-1})},
 \qquad V=\int_0^1 F''(v+s(u-v))\,ds .
\]
Here $W_\pm=\max\{\pm W,0\}$. The weight removes the drift, so $W_{zz}=(-\Delta_X+V+c^2/4)W$. By \eqref{eq:comparison-flux} and the observation following it, $\operatorname{div}\mathcal J\ge0$ with positive integral over some ball. For $z$ above this ball, integrate over $\{|X|<R,\,-R<z'<z\}$ and let $R\to\infty$. The lateral flux tends to zero by exponential decay in $|X|$, and the bottom flux is $O(R^{N-1}e^{-cR})$ by \eqref{eq:comparison-flux}. Thus
\[
 0<C^{-1}\le\int_{\R^{N-1}}\mathcal J\cdot e_z\,dX
 \le\tfrac12(A_+^2)'+CA_+^2 .
\]
For the upper bound, note that $|\partial_s p_u|=|Du_z|/u_z\le C$ and similarly for $v$. Thus the integrand is $e^{cz}((u-v)_+(u_z-v_z)+O((u-v)_+^2))$. The same inequality holds for $A_-$ upon interchanging $u$ and $v$. Multiplying by $e^{2Cz}$ and integrating in $z$, we conclude that $\liminf_{z\to\infty} A_\pm(z)>0$.

Let $\lambda_\pm$ be the Rayleigh quotients of $-\Delta_X+V$ on $W_\pm$ at height $z$. As $z\to\infty$,
\begin{equation}\label{eq:radial-gap}
 \lambda_\pm\ge-o(1),\qquad \lambda_++\lambda_-\ge\delta
\end{equation}
for some $\delta>0$. At height $z$ let $a,b$ be the radii of $\{u=0\}$ and $\{v=0\}$, respectively. Replacing $u,v$ in $V$ by $g(a-r),g(b-r)$ defines $\widetilde V$ on $\R$. By the uniform convergence proved above, $\|V-\widetilde V\|_{L^\infty(0,\infty)}=o(1)$. The operator $-\partial_{rr}+\widetilde V$ on $\R$ has the positive eigenfunction
\[
 \frac{g(a-r)-g(b-r)}{a-b}\quad(a\ne b),\qquad g'(a-r)\quad(a=b)
\]
with eigenvalue zero. Since $\widetilde V(\pm\infty)=F''(\mp1)>0$, zero is the simple isolated lowest eigenvalue. For fixed $D$ the gap is uniform on $|a-b|\le D$ by the min--max principle, since $\widetilde V(a+\cdot)$ depends continuously on $a-b$ in $L^\infty$.

To compare the radial quadratic form with the one-dimensional form, set $l=\min(a,b)/4$ and choose $\chi^2+\eta^2=1$ with $\chi=1$ on $[0,l]$, $\chi=0$ on $[2l,\infty)$ and $|\chi'|+|\eta'|\le C/l$. Splitting a radial test function $f$ into $\chi f,\eta f$ increases the quadratic form by $\int_0^\infty(\chi'^2+\eta'^2)f^2r^m\,dr$. On $[0,2l]$ both waves are close to $1$, so $V\ge\mu>0$. On $r\ge l$ we use $r^{m/2}\eta f$, extended by zero to the line. Integration by parts adds $m(m-2)/(4r^2)=O(l^{-2})$ to the potential $V$. Since $l\to\infty$, the first inequality in \eqref{eq:radial-gap} follows from the uniform approximation of $V$ by $\widetilde V$ and the nonnegativity of the one-dimensional form.

For the second inequality, fix $D$ so large that if $a>b+D$, then $u$ is close to $1$ for $2r\le a+b$ and $v$ is close to $-1$ for $2r\ge a+b$. Wherever $u<v$, the two values are therefore near the same well, so $V\ge\mu$ there and $\lambda_-\ge\mu$. Similarly $\lambda_+\ge\mu$ if $b>a+D$.

Suppose now $|a-b|\le D$. Decrease $\mu$ if necessary so that the spectral gap is at least $\mu$. Since both $W_+$ and $W_-$ are nonzero and orthogonal, we can choose $0\ne f\in\operatorname{span}\{W_+,W_-\}$ with $r^{m/2}\eta f$ orthogonal to the positive eigenfunction. By the same decomposition and the spectral gap estimate for $r^{m/2}\eta f$, the Rayleigh quotient of $f$ is at least $\mu-o(1)$. This quotient is a convex combination of $\lambda_\pm$ since $W_+W_-=D_XW_+\cdot D_XW_-=0$ almost everywhere. Thus at least one quotient is bounded below by $\mu-o(1)$, and \eqref{eq:radial-gap} holds with $\delta=\mu/2$.

The exponential tails give $W\in C^2(\R;L^2(\R^{N-1}))$. For large $z$, $A_\pm'=\pm A_\pm^{-1}\int W_\pm W_z\,dX$ is locally Lipschitz since $A_\pm>0$ and $f\mapsto f_\pm$ is Lipschitz in $L^2$. Differentiating almost everywhere and using Cauchy's inequality, we obtain
\[
 A_\pm A_\pm''=\int_{\{\pm W>0\}} W_z^2\,dX-(A_\pm')^2\pm\int W_\pm W_{zz}\,dX
 \ge(c^2/4+\lambda_\pm)A_\pm^2 ,
\]
where we used the equation for $W$ and integrated by parts in $X$.

Fix $0<k<c/2$. By the first inequality in \eqref{eq:radial-gap}, $A_\pm''\ge k^2A_\pm$ almost everywhere for large $z$. Thus $e^{kz}(A_\pm'-kA_\pm)$ is nondecreasing. In particular $A_\pm'-kA_\pm\ge-C_ke^{-kz}$. Since $\liminf A_\pm>0$, it follows that $A_\pm'/A_\pm\ge k-C_ke^{-kz}$. Letting $z\to\infty$ and then $k\uparrow c/2$, we have $\liminf A_\pm'/A_\pm\ge c/2$. To use the lower bound on the sum of the Rayleigh quotients, we differentiate $B=A_+A_-$ twice and obtain
\[
 B''/B\ge c^2/2+\delta+2(A_+'/A_+)(A_-'/A_-)\ge c^2+\delta/2
\]
almost everywhere for large $z$. Arguing as for $A_\pm$, we obtain $\liminf B'/B\ge\sqrt{c^2+\delta/2}>c$. On the other hand, $|u-v|\le2$ for $r\le C(1+z)$ and $|u-v|\le Ce^{-\kappa r}$ outside this ball, so $B\le Ce^{cz}(1+z)^{N-1}$, a contradiction.
\end{proof}

\begin{proof}[Proof of Corollary~\ref{cor:equal-intercepts}]
For fixed $z$, the initial value in \cite[(4.1), (4.4)]{Taniguchi2019} is an increasing function of $\max\{|x|,|y|-a\}$ for some $a\ge0$. In the wedge $x\ge|y|$ this maximum is at least $\max\{|y|,|x|-a\}$, with equality on both boundary rays. By parabolic comparison the solution dominates its reflection across $x=y$ in the wedge at each positive time. We first let time tend to infinity. After a vertical translation we then let the speed of the one-dimensional front for the approximating unbalanced equation tend to zero and obtain $U(x,y,z)\ge U(y,x,z)$ in the wedge. Since equality holds at $(R,0,\zeta)$, the strong maximum principle implies equality throughout the wedge. Together with evenness in each horizontal variable, this symmetry under interchange of $x,y$ implies invariance under a quarter-turn about the $z$-axis.

Since $U_z<0$ and $\{U=s\}$ is a graph over $\R^2$ for each $s\in(-1,1)$, $-U$ satisfies the hypotheses of Theorem~\ref{thm:reflection} for the potential $s\mapsto F(-s)$. Every tangent flow at infinity inherits the quarter-turn symmetry, which rules out a vertical plane. By Propositions~\ref{prop:backward-list} and~\ref{prop:circle-reflect}, $U$ is rotationally symmetric. The center is fixed by the quarter-turn, so the axis is the $z$-axis. By Theorem~\ref{thm:radial-uniqueness}, $-U$ is a vertical translate of the axially symmetric wave constructed in \cite{ChenEtAl2007} for this potential.
\end{proof}

\section{Gaussian moments near a plane of multiplicity two}\label{sec:gaussian-double}

In this section and the next we assume that every tangent flow at infinity is a vertical plane of multiplicity two. By Proposition~\ref{prop:backward-list}, the limiting positive phase is empty. We shall prove that the limiting plane is unique and that the first Gaussian moment in its normal direction converges after normalization as in Proposition~\ref{prop:dp-sharp}.

At scale $R$ and rescaled time $t=-1$ put $\tau=2\log R$, $\varepsilon=R^{-1}$ and $v(P)=u(RX,cR^2+R\zeta)$ for $P=(X,\zeta)$. Choose horizontal orthonormal coordinates $(\xi,y)$ and set $Y=(y,\zeta)$. The energy density, the negative of the discrepancy and the Gaussian measure are
\begin{gather*}
 e=\frac{\varepsilon}{2}|Dv|^2+\frac{F(v)}{\varepsilon},\qquad
 d=\frac{F(v)}{\varepsilon}-\frac{\varepsilon}{2}|Dv|^2,\\
 \rho\,dP=e^{-\xi^2/4}\,d\xi\,d\gamma(Y),\qquad d\gamma=(4\pi)^{-1}e^{-|Y|^2/4}\,dY.
\end{gather*}
At fixed $P=(X,\zeta)$ put $V=\partial_\tau v=P\cdot Dv/2+cR v_\zeta$ and
\begin{gather*}
 B=2\sigma-\int e\rho,\qquad q=\int \xi^2e\rho,\qquad h=\sqrt q,\\
 A=\int\varepsilon V^2\rho,\qquad D=\int d\rho,\qquad T=\int\varepsilon|D_Yv|^2\rho.
\end{gather*}
We omit $dP$ in integrals over $\R^3$ with weight $\rho$. By the proof of Proposition~\ref{prop:backward-list}, the Gaussian energy at every center and scale is at most $2\sigma$, so $B\ge0$. Modica's inequality gives $d\ge0$. By \eqref{eq:column-estimates}, $\int_{B_L}e\le CL^2$ uniformly in $R$. Using $\varepsilon V^2\le C(|P|^2+R^2)e$ and summing over annuli, we obtain for $L,R\ge1$ and $k\ge0$
\begin{equation}\label{eq:gaussian-energy-tail}
 \int_{|P|>L}(1+|P|)^k(e+R^{-2}\varepsilon V^2)\rho\le C_k e^{-L^2/8}.
\end{equation}

To minimize $q$ over the horizontal directions, consider the matrix $\int X\otimes X\,e\rho$ of second moments. For any vertical plane of multiplicity two through the origin the corresponding eigenvalues are $0$ and $4\sigma$. By \eqref{eq:gaussian-energy-tail} and Proposition~\ref{prop:backward-list} at $t=-1$, the two eigenvalues therefore tend to $0$ and $4\sigma$, respectively. For large $R$, choose a $C^1$ unit eigenvector $n(\tau)$ for the smaller eigenvalue and set $\xi=X\cdot n(\tau)$, $y=X\cdot n(\tau)^\perp$, where $n^\perp$ is $n$ rotated by $\pi/2$. Then $q$ is the smaller eigenvalue and $\int\xi y e\rho=0$. Unless otherwise specified, we use these rotating coordinates.

Primes on functions of scale denote differentiation in $\tau$. For $S_{ij}=\varepsilon v_i v_j-e\delta_{ij}$, the stress identity in \cite{Alikakos2011} and \eqref{eq:wave} in the rescaled variables give $\operatorname{div}S=(\varepsilon\Delta v-\varepsilon^{-1}F'(v))Dv=-cv_\zeta Dv$. Differentiating $e\rho$ in $\tau$ and taking the divergence of $\rho S$, we obtain
\begin{equation}\label{eq:moment-stress}
 \partial_\tau(e\rho)=\operatorname{div}(\varepsilon V Dv\,\rho)+(\varepsilon V^2+d/2)\rho,\qquad
 \operatorname{div}(\rho S)=(eP/2-\varepsilon V Dv)\rho .
\end{equation}
To differentiate $q$ we use $\int\varepsilon V\xi v_\xi\rho=q/2-D-T$, which follows by testing the normal component of the second identity with $\xi$. The term due to rotation vanishes since $\partial_\tau\xi$ is a multiple of $y$ and $\int\xi y e\rho=0$. Thus by the first identity and Cauchy's inequality,
\begin{equation}\label{eq:moment-q}
 B'=-A-D/2,\qquad q'=-q+2(D+T)+\int\xi^2(\varepsilon V^2+d/2)\rho,\qquad D+T\le q/2+\sqrt{qA}.
\end{equation}

We shall bound the variation of $n$ on $[\tau,\tau+1]$ by $C\sqrt{B(\tau)}$. To sum over these intervals we need a decay estimate for $B$. The main step is to prove $D+T=o(q)$ along any sequence with $A=O(q)$ and $\varepsilon|\log\varepsilon|=o(h)$. For this we show that in the coordinate $\xi/h$ every subsequential limit of the two layers has constant midpoint and half-width.

\subsection{The maximum in the \texorpdfstring{$\xi$}{xi}-direction}\label{subsec:normal-maximum}

Although $v\to-1$ in $L^1_{\rm loc}$, we shall show that $\max_{|\xi|\le1}v(\xi,Y)\to1$ locally uniformly in $Y$. Following \cite{Gui2008}, we use the Hamiltonian identity in the original variables
\[
 \Phi=F(u)-\tfrac12 u_x^2+\tfrac12 u_y^2\ge u_y^2+\tfrac12 u_z^2,\qquad
 \partial_x\Phi=\partial_y(u_xu_y)+(u_{zz}+cu_z)u_x .
\]
To estimate $\Phi$ pointwise, we adapt the argument in \cite{GuiEtAl2026} to \eqref{eq:wave}. The functions $P_\pm=G'(u)\pm u_x$ are positive by Lemma~\ref{lem:columns} and $u_z>0$. They satisfy
\[
 L_0P_\pm=F''(u)P_\pm-G'''(u)(2F(u)-|Du|^2).
\]
By \eqref{eq:potential}, $G''(s)=F'(s)/\sqrt{2F(s)}$ remains bounded as $s\to\pm1$. Hence $G'G'''=F''-(G'')^2$ is bounded on $(-1,1)$. Since $0\le2F(u)-|Du|^2\le P_+P_-\le2G'(u)P_\pm$, we have $|L_0P_\pm|\le CP_\pm$. Harnack's inequality for $P_\pm$ and $P_+P_-/2\le\Phi\le P_+P_-$ imply $\sup_{B_1}\Phi\le C\inf_{B_1}\Phi$ on every unit ball.

At a fixed height suppose $1\le W\le l$ and, for some $\kappa>0$, $e(u)\le Ce^{-\kappa W}$ on $|x|=2W$, $|y-b|\le2l$. Then
\begin{equation}\label{eq:horizontal-stress}
\begin{aligned}
 &\sup_{|x|\le2W}\int_{|y-b|<l}\Phi\,dy
 +\frac1W\int_{|x|<2W,\,|y-b|<l}\Phi\,dX\\
 &\qquad\le C\left(\frac Wl+
 \int_{|x|<2W,\,|y-b|<2l}u_z\,dX+l e^{-\kappa W}\right).
\end{aligned}
\end{equation}
Indeed, test the identity for $\partial_x\Phi$ on $|x|<2W$ with $(x/W+\operatorname{sgn}(x-x_0))\chi(y)^2$, where $|x_0|<2W$, $\chi=1$ on $|y-b|<l$, $\chi=0$ for $|y-b|\ge2l$ and $|\chi'|\le C/l$. Integrating by parts on the two sides of $x=x_0$ gives twice the integral of $\chi^2\Phi$ along this line and $1/W$ times its integral over $|x|<2W$. The mixed term is bounded by $\chi^2\Phi/(2W)+CW|\chi'|^2u_x^2$. By \eqref{eq:column-estimates} the integral of $CW|\chi'|^2u_x^2$ over the rectangle is at most $CW/l$. The estimate follows since $|u_{zz}|\le Cu_z$ and $u_x$ is bounded.

\begin{lemma}\label{lem:normal-maximum}
As $R\to\infty$, $v\to-1$ locally uniformly off $\{\xi=0\}$ and $\max_{|\xi|\le1}v(\xi,Y)\to1$ locally uniformly in $Y$.
\end{lemma}
\begin{proof}
Given any sequence $R\to\infty$, we may pass to a subsequence along which $n(\tau)$ and the rescaled flows converge. By the choice of $n(\tau)$ the limiting plane is $\{\xi=0\}$. The local energy lower bound in the proof of Lemma~\ref{lem:unit-diffuse} excludes intermediate values on compact sets off the plane. Since $G(v)\to0$ in $L^1_{\rm loc}$, the first assertion follows.

In the original variables take $n(\tau),n(\tau)^\perp$ as the $x$- and $y$-directions. Fix $L>1$ and $0<\delta<1/3$, and set $W=\delta R$. We apply \eqref{eq:horizontal-stress} with $b=0$, $l=2LR$ and $z\le cR^2/2$. For $|x|=2W$ and $|y|\le4LR$, $u$ is uniformly close to $-1$ in the cube of half-side $W/4$ centered at $(x,y,z)$ by the first assertion at height $cR^2$ and monotonicity in $z$. Thus \eqref{eq:well-ball} gives the boundary estimate in \eqref{eq:horizontal-stress} with $\kappa$ independent of $R$ and $\delta$. Since $\int_\R u_z\,dz=2$, averaging \eqref{eq:horizontal-stress} over $cR^2/4\le z\le cR^2/2$ shows that for large $R$ there is a height in this interval at which $\sup_{|x|\le2W}\int_{|y|<2LR}\Phi\,dy\le C_L\delta$. Harnack's inequality for $\Phi$ on unit balls then gives $\Phi\le C_L\delta$ on $|x|\le2W$, $|y|\le LR$. At an interior maximum of $u$ in $x$ we have $F(u)\le\Phi$, while at the endpoints $u$ is close to $-1$. Hence $\max_{|x|\le2W}u$ is within $C_L\sqrt\delta$ of either $1$ or $-1$. Since $u(0,0,z)\to1$ as $z\to\infty$, the maximum is close to $1$ at $y=0$. For small $\delta$, continuity in $y$ implies $\max_{|x|\le2W}u\ge1-C_L\sqrt\delta$ throughout $|y|\le LR$. By monotonicity the same inequality holds at $z=cR^2+R\zeta$ for $|\zeta|\le L$. Since $2W<R$, the second assertion follows by letting $R\to\infty$ and then $\delta\downarrow0$.
\end{proof}

\subsection{Integration in the normal direction}

Put $i(Y)=\int_{-1}^1 e\,d\xi$. In this and the next subsection, unless otherwise indicated, we integrate in $\xi$ over $[-1,1]$ and take integrals with weight $\rho$ over $\R^3$. By Lemma~\ref{lem:normal-maximum} and \eqref{eq:well-ball}, $e+G(v)=O_m(\varepsilon^m)$ on compact sets away from $\xi=0$ for every $m>0$.

As in \cite{LiuEtAl2026}, we integrate in the normal direction to estimate critical values near $1$. For fixed $Y$, let $\xi_*\in[-1,1]$ be any critical point of $v(\cdot,Y)$ and put $s=v(\xi_*,Y)$. Since $v_\xi(\xi_*,Y)=0$, Harnack's inequality for $P_\pm$ shows that $G'(v)\pm\varepsilon v_\xi$ are both comparable to $G'(s)$ for $|\xi-\xi_*|\le\varepsilon$. Integrating their product over the intersection of this interval with $[-1,1]$, of length at least $\varepsilon$, we obtain
\begin{equation}\label{eq:normal-maximum}
 F(s)\le C\int\left(d+\tfrac{\varepsilon}{2}|D_Yv|^2\right)\,d\xi .
\end{equation}
Fix a compact rectangle $K$ in the $Y$-plane. By Lemma~\ref{lem:normal-maximum}, $v_*(Y)=\max_{|\xi|\le1}v(\xi,Y)\to1$ uniformly on $K$. Hence for large $R$ the maximum is attained in the interior and $(1-v_*)^2\le C F(v_*)$ on $K$. Integrating $e\ge|\partial_\xi G(v)|$ on both sides of a maximum point and applying \eqref{eq:normal-maximum} there, we obtain uniformly on $K$
\[
 (2\sigma-i)_+\le C\int(d+\varepsilon|D_Yv|^2)\,d\xi+O_{K,m}(\varepsilon^m).
\]
For each $Y\in K$, $\varepsilon|Dv|\le C$ implies $e\ge F(v)/\varepsilon\ge C^{-1}\varepsilon^{-1}$ on an interval of length $C^{-1}\varepsilon$ about a zero of $v(\cdot,Y)$ in $[-1,1]$. Integrating $\xi^2 e\rho$ over these intervals and then over $K$ gives $q\ge C^{-1}\varepsilon^2$.

Having estimated $(2\sigma-i)_+$ on compact sets, we need only an upper bound for $\int(i-2\sigma)\phi\,d\gamma$, where $0\le\phi\in C_c^\infty(\R^2)$ equals one on $K$. To compare the localized energy with the total Gaussian energy, we use the solution of $Y\cdot D\psi-2\Delta\psi=\phi-\int\phi\,d\gamma$ given by Meckes~\cite[Lemmas~1(3) and~2(1)]{Meckes2009} and the bounds there on $D\psi$ and $D^2\psi$. Testing the tangential components of the second identity in \eqref{eq:moment-stress} with $-2D\psi$, we obtain
\[
 \left|\int e\rho\left(\phi(Y)-\int\phi\,d\gamma\right)dP\right|
 \le T\|D^2\phi\|_\infty+2\sqrt{AT}\|D\phi\|_\infty .
\]
Since $1-e^{-\xi^2/4}\le \xi^2/4$ and $e^{-\xi^2/4}$ is bounded below on $[-1,1]$, the preceding estimate gives $\int(i-2\sigma)\phi\,d\gamma+B\int\phi\,d\gamma\le C_\phi(T+\sqrt{AT}+q)$. The estimate for $(2\sigma-i)_+$ on $\operatorname{supp}\phi$ and $B\ge0$ now give
\begin{equation}\label{eq:dp-column}
 B+\|i-2\sigma\|_{L^1(K)}
 \le C_K(q+D+T+\sqrt{AT})+O(\varepsilon^m).
\end{equation}
The same bound holds with $\int 2F(v)/\varepsilon\,d\xi=i+\int d\,d\xi$ in place of $i$. Since $h\ge C^{-1}\varepsilon$, the errors $O(\varepsilon^m)$ are $o(h^2)$ for $m>2$.

Since $c v_\zeta=\varepsilon(V-P\cdot Dv/2)$ and $\varepsilon v_\xi^2\le e$, on every compact set $K\subset\R^3$ we have
\begin{equation}\label{eq:dp-chemical}
 \int_K c^2 v_\zeta^2/\varepsilon\le C_K(A+q+T).
\end{equation}

To control the concentration of energy in $y$, fix $0\le\chi\in C_c^\infty(\R)$. For $a\in C^1([-1,1])$ with $|a|\le1$, set $U(y)=\iint\chi(\zeta)a(\xi)(e-\varepsilon v_y^2)\,d\xi\,d\zeta$. Let $I$ be a subinterval of a fixed bounded $y$-interval. Multiply the $y$-component of $\operatorname{div}S=-cv_\zeta Dv$ by $\chi a$ and integrate by parts in $\xi$ and $\zeta$. By Cauchy's inequality and \eqref{eq:dp-column}, \eqref{eq:dp-chemical} and \eqref{eq:moment-q}, we obtain
\begin{equation}\label{eq:normal-stress}
 \int_I|U'|\le C\left(\|a'\|_\infty\sqrt{|I|+q+A}+\sqrt{q+A}\right)
 \left(\int_{I\times\operatorname{supp}\chi}\int_{-1}^1\varepsilon|D_Yv|^2\,d\xi\,dY\right)^{1/2}
 +C\varepsilon^m .
\end{equation}
The terms at $\xi=\pm1$ are $O(\varepsilon^m)$ for every $m\ge2$. The constant $C$ in the estimate depends on the fixed $y$-interval, $\chi$ and $m$.

\begin{lemma}\label{lem:phase-position}
For each compact $K\subset\R^3$ and $s\in(-1,1)$, we have $|\xi|\le C_{K,s}\sqrt{q+A}$ wherever $v(\xi,Y)\ge s$ in $K$, for all sufficiently large $R$.
\end{lemma}
\begin{proof}
If the bound on $|\xi|$ failed along a sequence of points, monotonicity in $\zeta$ and Lemma~\ref{lem:normal-maximum} would give a crossing of a fixed level in $(-1,s)$ at every height in a common interval above these points. We estimate the energy required for these crossings.

Suppose $\ell\to0$, $\varepsilon=o(\ell)$ and $q+A=O(\ell^2)$. Fix a bounded open rectangle $K$ in the $Y$-plane. On $[-1,1]\times K$ let $0\le a(\xi)\le1$ satisfy $|a'|\le C/\ell$ and $\int ae\,dP=o(1)$. Take $y_j\to y_*$ and a nondegenerate closed interval $J$ with $\{y_*\}\times J\subset K$. We first rule out the possibility that for every $\zeta\in J$ there is a point $(\xi,y_j,\zeta)$ with $|\xi|\le1$, $a(\xi)\ge a_0>0$ and $v$ in a fixed compact subinterval of $(-1,1)$.

Suppose such points exist. Take $\chi$ supported in the vertical interval of $K$ and equal to one near $J$. On the $y$-interval of $K$, $\|U\|_{L^1}=o(1)$ and \eqref{eq:normal-stress} gives $\int_I|U'|\le C\sqrt{|I|+\ell^2}$ since $T=O(\ell^2)$. Thus $U\to0$ uniformly on compact subintervals. On the strip $|y-y_j|<\ell$, integration of $U$ and the bound on $T$ give $\int\chi ae\,dP=o(\ell)+O(T)=o(\ell)$. At each of the points $(\xi,y_j,\zeta)$ the gradient bound gives $r^{-2}\int_{B_r}e\ge c_0>0$ for $r\asymp\varepsilon$. Since $|a'|\le C/\ell$, we can choose $\kappa\in(0,1/2)$ independent of $j$ and $\zeta$ so that $a\ge a_0/2$ on $B_{\kappa\ell}$. These balls lie in the cylinder where $\chi=1$ and $|\xi|<1$, since their centers satisfy $\xi=o(1)$ by Lemma~\ref{lem:normal-maximum}.

Following \cite{RogerSchatzle2006,DondlWojtowytsch2017}, we center coordinates at $(\xi,y_j,\zeta)$ and test $\operatorname{div}S=-cv_\zeta Dv$ with $P(\min\{r^{-2},|P|^{-2}\}-(\kappa\ell)^{-2})_+$. Since $-\operatorname{tr}S=2e+d$ and $d\ge0$, Young's inequality gives
\[
 c_0\le C\ell^{-2}\int_{B_{\kappa\ell}}e+C\int_{B_{\kappa\ell}}c^2v_\zeta^2/\varepsilon .
\]
The last term is $O(\ell^2)$ by \eqref{eq:dp-chemical}. Hence each ball of radius $\kappa\ell$ contributes at least $C^{-1}\ell^2$ to the integral of $\chi ae$. Heights in $J$ spaced $\ell$ apart give at least $C^{-1}/\ell$ disjoint balls in the strip, contradicting $\int\chi ae\,dP=o(\ell)$.

If the assertion of the lemma fails, there are points in a fixed compact set with $v(\xi_j,y_j,\zeta_j)\ge s$, $y_j\to y_*$ and $q+A=o(\ell^2)$ for $\ell=|\xi_j|$. Then $\ell\to0$ by Lemma~\ref{lem:normal-maximum} and $\varepsilon=o(\ell)$ since $q\ge C^{-1}\varepsilon^2$. Take $a(\xi)=\xi^2/(\ell^2+\xi^2)$, so $\int ae\,dP\le C_Kq/\ell^2=o(1)$ on fixed rectangles. Choose $J$ above all $\zeta_j$. By monotonicity, $v(\xi_j,y_j,\zeta)\ge s$ for every $\zeta\in J$. Between $\xi_j$ and $\operatorname{sgn}(\xi_j)$ we have $a\ge1/2$. Since $v\to-1$ at the latter endpoint, $v$ crosses a fixed level in $(-1,s)$ on this interval for every $\zeta\in J$, a contradiction.
\end{proof}

\begin{lemma}\label{lem:dp-profile}
Suppose $R\to\infty$, $A=O(h^2)$ and $\varepsilon=o(h)$. After passing to a subsequence there are continuous functions $b,w$ on $\R$, with $w\ge0$ and $w\in H^1_{\rm loc}(\R)$, such that, writing $b_\pm=b\pm w$,
\[
 \int_{-1}^1 f(\xi/h)e\,d\xi\longrightarrow \sigma[f(b_-)+f(b_+)]\quad\text{in }L^1_{\rm loc}(dY)
\]
for every continuous $f$ of at most quadratic growth. For each continuous $p(y)$ of polynomial growth, $h^{-1}\int\xi p(y)e\rho\to2\sigma\int pb\,d\gamma$. Moreover, $2\sigma\int b^2\,d\gamma\le1$ and $\int yb\,d\gamma=0$.

For every $s\in(-1,1)$, points with $|\xi|\le1$ and $v\ge s$ satisfy $\operatorname{dist}(\xi/h,[b_-(y),b_+(y)])=o(1)$ uniformly for $Y$ in compact sets. Also $v(hr,Y)\to1$ uniformly on compact subsets of $\{(r,Y):b_-(y)<r<b_+(y)\}$.
\end{lemma}
\begin{proof}
Fix a compact rectangle $K$ in the $Y$-plane. Choose $s_->-1$ close enough to $-1$ for \eqref{eq:well-ball} to apply where $v<s_-$. By Lemma~\ref{lem:phase-position}, $|\xi|\le C_Kh$ wherever $v\ge s_-$ in a fixed neighborhood of $[-1,1]\times K$. Thus for $Y\in K$ and $2C_Kh<|\xi|\le1$, \eqref{eq:well-ball} bounds $e$ by $C\varepsilon^{-1}\exp[-\kappa\min(|\xi|-C_K h,1)/\varepsilon]$. Integrating in $\xi$, we obtain uniformly on $K$
\[
 \int_{2C_Kh<|\xi|\le1}\bigl(1+(\xi/h)^2\bigr)e\,d\xi=o(1),
 \qquad h^{-1}\int_{2C_Kh<|\xi|\le1}G(v)\,d\xi=o(1).
\]
On $K$ we have $\int(1+(\xi/h)^2)e\,d\xi\le C_K i+o(1)$, where the right hand side is uniformly integrable since $i\to2\sigma$ in $L^1(K)$ by \eqref{eq:dp-column}. Put $W(Y)=\int G(v)\,d\xi$. Since $G(-1)=0$ and $G(1)=\sigma$, we use $W/\sigma$ to approximate the width of the positive phase along each normal segment. The tail bound gives $W/h=O_K(1)$.

Cauchy's inequality along each normal segment gives
\[
 |D_YW|^2\le\left(\int G'(v)^2/\varepsilon\,d\xi\right)
             \left(\int\varepsilon|D_Yv|^2\,d\xi\right).
\]
By \eqref{eq:dp-column}, the first factor converges to $2\sigma$ in $L^1_{\rm loc}$. Since $T=O(h^2)$ by \eqref{eq:moment-q}, $W/h$ is bounded in $BV_{\rm loc}$. Moreover, $\int_K|W_\zeta|/h=O_K(\varepsilon)$ by Cauchy's inequality and \eqref{eq:dp-chemical}. By compactness and the local uniform bound, $W/h$ converges along a subsequence in $L^2_{\rm loc}$ to a function $2\sigma w(y)$ independent of $\zeta$. Dividing $W_y/h$ by the square root of the first factor, we obtain a quotient bounded in $L^2_{\rm loc}$ whose denominator converges strongly to $\sqrt{2\sigma}$ in $L^2_{\rm loc}$. Since $W_y/h\to2\sigma w'$ in distributions, the quotient converges weakly to $\sqrt{2\sigma}\,w'$. Hence $w\in H^1_{\rm loc}$ and by weak lower semicontinuity, for $0\le\chi\in C_c^\infty(\R^2)$,
\begin{equation}\label{eq:half-width-gradient}
 \liminf \frac{1}{h^2}\int\chi\int \varepsilon v_y^2\,d\xi\,dY
 \ge 2\sigma\int\chi |w'|^2\,dY .
\end{equation}

Let $r_-$ and $r_+$ be the least and greatest $r$ such that $|hr|\le1$ and $v(hr,Y)\ge0$. By Lemmas~\ref{lem:normal-maximum} and~\ref{lem:phase-position}, they exist for large $R$ and are uniformly bounded for $Y$ in compact sets. Passing to a subsequence by \eqref{eq:dp-column} and \eqref{eq:moment-q}, we may assume $i\to2\sigma$ and $\int(d+\varepsilon|D_Yv|^2)\,d\xi\to0$ for almost every $Y$. Fix such a $Y$ and a small $\delta>0$. By \eqref{eq:normal-maximum}, for large $R$ the function $v(\cdot,Y)$ on $[-1,1]$ has no critical value in $[-1+\delta,1-\delta]$. Since $v_*(Y)\to1$ and $v(\pm1,Y)\to-1$, $v$ crosses this interval an even number of times, at least twice. Four crossings would imply, by $e\ge|\partial_\xi G(v)|$, that $i(Y)\ge4\int_{-1+\delta}^{1-\delta}G'>2\sigma$ for small fixed $\delta$, contrary to $i(Y)\to2\sigma$. Since $F$ has a positive lower bound on this interval, each of the two crossings has length $O_\delta(\varepsilon/h)=o(1)$ in $r$. Its energy is at least $\int_{-1+\delta}^{1-\delta}G'=\sigma-O(\delta^2)$, leaving $O(\delta^2)+o(1)$ outside the two crossings.

Extend $G(v(hr,Y))$ by zero for $|hr|>1$. The two crossings contain $r_-$ and $r_+$, respectively. Using also the bounds for $2C_Kh<|\xi|\le1$, we obtain as $R\to\infty$ and then $\delta\downarrow0$,
\[
 \int f(\xi/h)e\,d\xi-\sigma[f(r_-)+f(r_+)]\to0,\qquad
 \int_\R |G(v(hr,Y))-\sigma\mathbf1_{(r_-,r_+)}(r)|\,dr\to0 .
\]
By uniform integrability both limits hold in $L^1_{\rm loc}(dY)$. Thus $(r_+-r_-)/2\to w$ in local $L^2$.

For fixed $y$ the intervals $[r_-,r_+]$ are nested in $\zeta$ by vertical monotonicity. The distance between their midpoints is at most half the difference of their lengths. Since the limiting length $2w(y)$ is independent of $\zeta$, $r_-+r_+$ differs from its average against any fixed $0\le\chi\in C_c^\infty(\R)$ of integral one in $\zeta$ by $o(1)$ in local $L^1$. Take $a=\xi$ in \eqref{eq:normal-stress}. Averaging the first moment with $f(r)=r$ against $\chi$ and using $T/h=O(h)$, we obtain $U/h-\sigma(r_-+r_+)\to0$ in local $L^1(dY)$. On subintervals $I$ of a fixed bounded $y$-interval we have $h^{-1}\int_I|U'|\le C(\sqrt{|I|}+h)$. By compactness $U/h$ converges locally uniformly along a subsequence to a continuous function $2\sigma b(y)$. Thus $r_\pm\to b\pm w$ in local $L^2$, giving the asserted limit of the normal integrals and $G(v(hr,Y))\to\sigma\mathbf1_{(b_-(y),b_+(y))}(r)$ in local $L^1(dr\,dY)$.

For $f(r)=r^2$ the factor $e^{-\xi^2/4}$ does not change the local limit, since it tends uniformly to one on $|\xi|\le 2C_Kh$ and the second moment over $2C_Kh<|\xi|\le1$ is $o(1)$. Thus $q=h^2$ and Fatou's lemma give $2\sigma\int b^2\,d\gamma\le1$. Consider now the first moment $h^{-1}\int\xi p(y)e\rho$. For $|Y|\le M$, we may restrict the integral to $|\xi|\le1$ and replace $e^{-\xi^2/4}$ by one. The error is $O_{p,M}(q/h)=O_{p,M}(h)$ since $|\xi|\,|1-e^{-\xi^2/4}|\le C\xi^2$ on $|\xi|\le1$ and $|\xi|\le\xi^2$ for $|\xi|>1$. On $|Y|>M$, Cauchy's inequality bounds the integral in absolute value by $(\int_{|Y|>M}p^2e\rho)^{1/2}$. By \eqref{eq:gaussian-energy-tail} the tail tends to zero as $M\to\infty$ uniformly in $R$, proving the first moment limit. For $p=y$ we have $\int\xi y e\rho=0$, so $\int yb\,d\gamma=0$.

Suppose one of the two uniform convergence statements in the lemma fails. Choose a sequence with $Y_j\to(y_0,\zeta_0)$ and $\xi_j/h\to r_0$. In the first case $v(\xi_j,Y_j)\ge s$ and $r_0$ lies outside $[b_-(y_0),b_+(y_0)]$, by Lemma~\ref{lem:phase-position} and continuity of the endpoints. In the second case $r_0$ is in the interior of this interval but $v(\xi_j,Y_j)$ stays away from $1$. Choose a smooth cutoff $0\le\psi\le1$ equal to one near $r_0$, supported in an interval containing neither $b_-(y)$ nor $b_+(y)$ for $Y$ in a rectangle $K$ about $(y_0,\zeta_0)$. Taking $f=\psi$ gives $\int_{[-1,1]\times K}\psi(\xi/h)e\,dP=o(1)$. By Cauchy's inequality, $\int_{K\times\R}\psi(r)|\partial_y G(v(hr,Y))|\,dr\,dY=o(1)\sqrt T/h=o(1)$. Thus where $\psi=1$, $G(v(hr,Y))$ tends to $0$ in the first case and to $\sigma$ in the second, in $L^1(dr\,d\zeta)$ uniformly in $y$ on $K$. Vertical monotonicity gives $L^1(dr)$ convergence uniformly on smaller rectangles by averaging above and below each height. But $v(\xi_j,y_j,\zeta)$ stays away from $-1$ on a fixed interval above $\zeta_0$ in the first case, and from $1$ on a fixed interval below $\zeta_0$ in the second. At every such height there must be a crossing of a fixed intermediate level where $\psi=1$. The argument in Lemma~\ref{lem:phase-position} with $\ell=h$ and $a(\xi)=\psi(\xi/h)$ rules this out.
\end{proof}

\subsection{The limiting half-width}

\begin{proposition}\label{prop:width-rigidity}
Along a subsequence as in Lemma~\ref{lem:dp-profile}, suppose that $b$ is constant and $\varepsilon(1+|\log\varepsilon|)=o(h)$. Then $w$ is constant on $\R$ and $D+T=o(h^2)$.
\end{proposition}
\begin{proof}
By comparing $w$ with affine functions we show that $\{w>0\}$, if nonempty, is an interval on which $w$ is concave. At a finite endpoint the one-sided averages of the rescaled stress would stay a fixed distance apart, contrary to the stress estimate \eqref{eq:normal-stress}.

For $Y$ in a compact subset of $\{w>0\}\times\R$, Lemma~\ref{lem:dp-profile} and \eqref{eq:well-ball} give $1-v+\varepsilon|Dv|\le Ce^{-\kappa h/\varepsilon}$ in balls of radius comparable to $h$ about $(hb,Y)$. Since $\varepsilon|\log\varepsilon|=o(h)$, the exponential decays faster than any power of $h$ or $\varepsilon$.

By \eqref{eq:moment-q} and \eqref{eq:dp-chemical}, the integral of $\varepsilon|D_Yv|^2+c^2v_\zeta^2/\varepsilon$ over $[-1,1]\times K$ is $O_K(h^2)$ for any bounded open rectangle $K$ in the $Y$-plane. Lemma~\ref{lem:dp-profile} with $f(r)=(r-b)^2$ gives $h^{-2}\int(\xi-hb)^2e\,d\xi\to 2\sigma w^2$ in local $L^1$. Let $\nu$ be a local weak limit of $h^{-2}\int(d+\varepsilon|D_Yv|^2)\,d\xi\,dY$. Test the normal component of $\operatorname{div}S=-cv_\zeta Dv$ with $(\xi-hb)\phi(Y)$, where $\phi\in C_c^1(K)$. Using $-S_{\xi\xi}=d+\varepsilon|D_Yv|^2$, $\varepsilon v_\xi^2\le e$ and the two integral estimates above, Cauchy's inequality gives
\[
 \left|\int\phi\,d\nu\right|\le C_K\left(\int_K w^2(|D_Y\phi|^2+\phi^2)\,dY\right)^{1/2}.
\]
On any compact interval, smooth functions approximating $w$ in $H^1$ also converge to $w$ uniformly. We may therefore test with $\phi=\psi\eta(w/\delta)$, for $\psi\in C_c^1(K)$ and a smooth cutoff $\eta$ equal to one near zero and supported in $(-1,1)$. Since $w^2|D_Y\eta(w/\delta)|^2\le C|w'|^2\mathbf1_{\{0<w<\delta\}}$, letting $\delta\downarrow0$ shows that $\nu$ vanishes on $\{w=0\}\times\R$. By \eqref{eq:normal-maximum}, any corresponding weak limit of $h^{-2}(1-v_*)^2\,dY$ is dominated by $C\nu$ and vanishes on $\{w>0\}\times\R$ by the exponential estimate. Hence for every compact rectangle $K$ in the $Y$-plane,
\begin{equation}\label{eq:width-zero}
 \nu(\{w=0\}\times\R)=0,\qquad \int_K(1-v_*)^2\,dY=o(h^2).
\end{equation}

Fix $0\le\chi\in C_c^\infty(\R)$ with $\int\chi\,d\zeta=1$. By \eqref{eq:dp-column}, the measures $h^{-2}\int\chi(\zeta)(i(Y)-2\sigma)\,d\zeta\,dy$ have locally bounded total variation. Denote by $\mu$ a weak limit along a further subsequence. The total variation $\int_{-1}^1|\partial_\xi G(v)|\,d\xi$ is at least $2G(v_*)-O(\varepsilon^m)$ by the exponential estimate at $\xi=\pm1$. Since $e\ge|\partial_\xi G(v)|+\varepsilon|D_Yv|^2/2$, \eqref{eq:width-zero} and \eqref{eq:half-width-gradient} give $\mu\ge\sigma|w'|^2\,dy$.

Take $r<s$ and a positive Lipschitz function $\phi$ on $[r,s]$ with $\phi(r)<w(r)$ and $\phi(s)<w(s)$. We claim that
\begin{equation}\label{eq:width-comparison}
 \mu(\{\phi>w\})\le\sigma\int_{\{\phi\ge w\}}|\phi'|^2\,dy ,
\end{equation}
where both sets lie in $(r,s)$. For $\zeta\in\operatorname{supp}\chi$, apply \eqref{eq:upper-flux} to the region $r<y<s$, $|\xi-hb|<h\phi(y)$ in the rescaled horizontal plane. The flux through the ends $y=r,s$ is exponentially small by \eqref{eq:well-ball} since $\phi<w$ there. Put $d_\pm=\sigma-G(v(h(b\pm\phi(y)),y,\zeta))$. Since $b$ is constant, the two lateral curves have length element $\sqrt{1+h^2|\phi'|^2}\,dy$. Dropping the nonnegative dissipation and subtracting $\int_r^s(d_++d_-)\,dy$ from both sides, we obtain, uniformly in $\zeta$,
\[
\begin{aligned}
 &\int_r^s\left[\int_{|\xi-hb|<h\phi(y)}(e-\varepsilon v_\zeta^2)\,d\xi-d_+-d_-\right]dy\\
 &\qquad\le\int_r^s(d_++d_-)\left(\sqrt{1+h^2|\phi'|^2}-1\right)dy+o(h^2).
\end{aligned}
\]
We average against $\chi(\zeta)$ and divide by $h^2$. Since $d_++d_-\le2\sigma$ and $\sqrt{1+h^2|\phi'|^2}-1\le h^2|\phi'|^2/2$, the resulting integrand on the right is bounded by $\sigma|\phi'|^2$. Both $d_\pm$ tend to zero on $\{\phi<w\}$, so the upper limit is at most the right hand side of \eqref{eq:width-comparison}.

Consider the signed measures in $y$ given by the resulting integrands on the left. By \eqref{eq:dp-chemical}, the contribution of $\varepsilon v_\zeta^2$ is $O(\varepsilon^2)$ in total variation. Put $v_\phi=\max_{|\xi-hb|\le h\phi(y)}v(\xi,Y)$. If $w(y)\le(\min\phi)/2$, Lemma~\ref{lem:dp-profile} implies $v_\phi=v_*(Y)$. Otherwise the same lemma and \eqref{eq:well-ball} give $1-v_\phi\le1-v(hb,Y)=o(h^2)$ uniformly for these $y$ and $\zeta\in\operatorname{supp}\chi$. In either case it follows from \eqref{eq:width-zero} that $\int\chi(\sigma-G(v_\phi))\,dy\,d\zeta=o(h^2)$. Integrating $e\ge|\partial_\xi G(v)|$ on both sides of a point where $v=v_\phi$, we obtain $\int_{|\xi-hb|<h\phi(y)}e\,d\xi\ge d_++d_--2(\sigma-G(v_\phi))$. Together with the bound on the vertical derivative, this shows that the negative parts of the measures have mass $o(1)$ on $(r,s)$.

On compact subsets of $\{\phi>w\}$, Lemma~\ref{lem:dp-profile} and \eqref{eq:well-ball} give $\int_{|\xi|\le1,\ |\xi-hb|\ge h\phi(y)}e\,d\xi=o(h^2)$ and $d_\pm=\sigma+o(h^2)$. Thus these measures converge weakly to $\mu$ on $\{\phi>w\}$. Exhaustion by compact subsets of $\{\phi>w\}$ now gives \eqref{eq:width-comparison}.

For $r<s$ with $w(r),w(s)>0$, let $\phi$ be the affine function with endpoint values $w(r)-\delta,w(s)-\delta$. Choose $\delta\downarrow0$ so that $\phi>0$ and $|\{\phi=w\}|=0$. On each component of $\{\phi>w\}$ the affine function $\phi$ agrees with $w$ at both endpoints. If there were such a component, we would have $\int_{\{\phi>w\}}|\phi'|^2<\int_{\{\phi>w\}}|w'|^2$, contrary to \eqref{eq:width-comparison} and $\mu\ge\sigma|w'|^2\,dy$. Letting $\delta\downarrow0$ shows that $\{w>0\}$ is an interval if nonempty, and $w$ is concave there.

Fix $[r,s]\subset\{w>0\}$ and put $\phi(y)=w(y)+\delta(y-r)(s-y)$ on a slightly larger interval compactly contained in $\{w>0\}$. For small $\delta>0$, $\phi$ is positive and Lipschitz by concavity of $w$, and $\{\phi>w\}=(r,s)$. Letting $\delta\downarrow0$ in \eqref{eq:width-comparison} gives $\mu((r,s))\le\sigma\int_r^s|w'|^2$. Hence $\mu=\sigma|w'|^2\,dy$ on $\{w>0\}$.

Suppose $\{w>0\}$ has a finite endpoint $y_0$. Take $a\equiv1$ in \eqref{eq:normal-stress} and put $P_h=(U-2\sigma)/h^2$. Near $y_0$, on the side where $w=0$, the contribution of $h^{-2}\iint\chi\varepsilon v_y^2\,d\xi\,d\zeta$ vanishes by \eqref{eq:width-zero}, so $P_h\,dy\rightharpoonup\mu\ge0$ there. On the side where $w>0$, \eqref{eq:half-width-gradient} bounds every weak limit of $P_h\,dy$ from above by $\mu-2\sigma|w'|^2\,dy=-\sigma|w'|^2\,dy$. Concavity and $w(y_0)=0$ bound $|w'|$ away from zero near $y_0$ on this side. Since $A+q=O(h^2)$ and $\nu(\{y_0\}\times\R)=0$, \eqref{eq:normal-stress} gives
\[
 \lim_{r\downarrow0}\limsup_{h\to0}\int_{y_0-r}^{y_0+r}|P_h'|=0.
\]
The averages of $P_h$ against two smooth probability densities, one supported in $(y_0-r,y_0)$ and the other in $(y_0,y_0+r)$, differ by at most the integral above. This contradicts the one-sided bounds, which keep the two averages a fixed positive distance apart as $h\to0$ for all small $r$. Thus if $w$ is not identically zero, it is positive and concave on $\R$, hence constant.

To estimate $D+T$ on the whole space, set $a(\xi)=\max\{-1,\min\{\xi,1\}\}$ and test the second identity in \eqref{eq:moment-stress} with $a^2P$. Since $|\xi(a^2)'|\le2a^2$, all terms in $S:D(a^2P)$ are bounded by $Ca^2e$ except $\varepsilon(a^2)'v_\xi Y\cdot D_Yv$. Using $|(a^2)'|\le2|a|$ and $\varepsilon|Dv|^2\le e$, we bound the integrals of this term and $\varepsilon a^2 V P\cdot Dv$ by $(2\sqrt T+\sqrt A)(\int a^2|P|^2e\rho)^{1/2}$. Hence
\[
 L^2\int_{|P|>L}a^2e\rho\le\int a^2|P|^2e\rho\le C(q+T+A)=O(h^2).
\]
On $|\xi|\ge1$ we have $a^2=1$, and on the part in $|P|\le L$ we have $e=O_L(\varepsilon^3)=o_L(h^2)$ by Lemma~\ref{lem:normal-maximum} and \eqref{eq:well-ball}. Letting first $h\to0$ and then $L\to\infty$, we obtain $\int_{|\xi|\ge1}e\rho=o(h^2)$.

Choose $0\le\chi_L\le1$ equal to one on $|Y|\le L$, zero on $|Y|\ge2L$, with $|D\chi_L|\le C/L$. To retain unit slope in $\xi$ near each layer and make the test function vanish at $hb_\pm$ for $|Y|\le L$, set $a_h=a(\xi)-hb-hw\chi_L(Y)\,\mathrm{sgn}(\xi-hb)$. On $|\xi|\le1$, $|Y|\le L$, we have $(a_h/h)^2=(|\xi/h-b|-w)^2$ almost everywhere. Its integral against $e\rho\,dP$ tends to zero by Lemma~\ref{lem:dp-profile}, since $|b_\pm-b|=w$. Since $a_h$ is bounded, $\int_{|\xi|>1}a_h^2e\rho=o(h^2)$. For $|Y|>L$ use $a_h^2\le C_{b,w}(a^2+h^2)$, the bound on $\int_{|P|>L}a^2e\rho$ and \eqref{eq:gaussian-energy-tail}. Thus $\limsup_{h\to0}h^{-2}\int a_h^2e\rho\le C_{b,w}(L^{-2}+e^{-L^2/8})$.

Test the normal component of the second identity in \eqref{eq:moment-stress} with $a_h$ on either side of $\xi=hb$. On each side $\partial_\xi a_h=\mathbf1_{\{|\xi|<1\}}$ almost everywhere. Since $0\le-S_{\xi\xi}\le e$, the omitted integral over $|\xi|\ge1$ is $o(h^2)$. The jump of $a_h$ at $\xi=hb$ is $-2hw\chi_L$. If $w>0$, the exponential estimate at $\xi=hb$ bounds the resulting boundary term by $C_L(h/\varepsilon)e^{-\kappa_L h/\varepsilon}=o_L(h^2)$. Since $|D_Ya_h|\le Ch/L$, Cauchy's inequality gives
\[
 D+T\le (h/2+\sqrt A)\left(\int a_h^2e\rho\right)^{1/2}
       +C h\sqrt T/L+o_L(h^2).
\]
Divide by $h^2$, then let $h\to0$ and $L\to\infty$.
\end{proof}

\subsection{The direction and the center}

To apply Proposition~\ref{prop:width-rigidity}, we need to show that the limiting midpoint $b(y)$ from Lemma~\ref{lem:dp-profile} is constant. We keep the normal fixed as the scale increases and show that $b$ is orthogonal to every nonconstant Hermite polynomial.

Write $K=\varepsilon V^2+d/2$. For any large $\tau_0$ we integrate over $\tau=\tau_0+t$, $t\ge0$, with $d\mu=e^{-t/2}\rho\,dP\,dt$. The time weight is the integrating factor in the equation for the quadratic Hermite mode. Since $-B'=\int K\rho$, we have $\int K\,d\mu\le B(\tau_0)$. For each fixed polynomial $\phi(P)$ we have
\begin{equation}\label{eq:weighted-dissipation}
 \int |\phi|K\,d\mu\le C_\phi B(\tau_0)^{3/4}.
\end{equation}
Indeed, testing the first identity in \eqref{eq:moment-stress} with $\phi^4$ and integrating by parts in $t$ gives
\[
 \int\phi^4K\,d\mu\le \tfrac12\int\phi^4 e\,d\mu
 +\left(\int\varepsilon V^2\,d\mu\right)^{1/2}
  \left(\int|D(\phi^4)|^2e\,d\mu\right)^{1/2}\le C_\phi .
\]
The boundary term at infinity vanishes by \eqref{eq:gaussian-energy-tail} and the initial term is nonpositive. H\"older's inequality now gives \eqref{eq:weighted-dissipation}.

Put $s_\varepsilon=\varepsilon^2(1+|\log\varepsilon|)^2$.
\begin{lemma}\label{lem:normalized-width}
For each $\kappa>0$ there is $C_\kappa$ such that for all sufficiently large $R$, $D+T\le\kappa(q+A)+C_\kappa s_\varepsilon$.
\end{lemma}
\begin{proof}
Suppose that for some $\kappa>0$ we have $D+T>\kappa(q+A)+j s_\varepsilon$ at $\tau_j\to\infty$. Since $D+T\le q/2+\sqrt{qA}$, at these scales $A=O(q)$ and $s_\varepsilon=o(q)$. By \eqref{eq:dp-column}, $B(\tau_j)=O(h_j^2)$, where $h_j=h(\tau_j)$. Pass to a subsequence as in Lemma~\ref{lem:dp-profile}.

Take $\tau_0=\tau_j$ in \eqref{eq:weighted-dissipation} and keep the coordinates $\xi=X\cdot n(\tau_j)$, $y=X\cdot n(\tau_j)^\perp$ fixed for all $t\ge0$. For each fixed polynomial in $\xi,y$, the constant in \eqref{eq:weighted-dissipation} is independent of $j$ by \eqref{eq:gaussian-energy-tail}. At $t=0$ we have $\int\xi^2e\rho=h_j^2$. Testing the first identity in \eqref{eq:moment-stress} with $\xi^2$ and integrating in $t$ as above, we obtain
\[
 \tfrac12\int\xi^2 e\,d\mu
 =h_j^2-2\int\xi\varepsilon Vv_\xi\,d\mu+\int\xi^2 K\,d\mu
 \le h_j^2+Ch_j\left(\int\xi^2 e\,d\mu\right)^{1/2}+Ch_j^{3/2}.
\]
Hence $\int\xi^2 e\,d\mu=O(h_j^{3/2})$. We now test the normal component of the second identity with $\xi$ and integrate against $e^{-t/2}$ in $t$. By Cauchy's inequality and $\int\varepsilon V^2\,d\mu\le B(\tau_j)$, we have $\int\varepsilon|D_Yv|^2\,d\mu\le\int(\xi^2e+\varepsilon V^2/2)\,d\mu=O(h_j^{3/2})$. Since $\varepsilon|D_Yv|^2\le e$, H\"older's inequality gives
\[
 \int|\phi|\varepsilon|D_Yv|^2\,d\mu
 \le\left(\int\phi^4 e\,d\mu\right)^{1/4}
    \left(\int\varepsilon|D_Yv|^2\,d\mu\right)^{3/4}
 \le C_\phi h_j^{9/8}.
\]

For a Hermite polynomial $p(y)$ of degree $m\ge2$ satisfying $p''-yp'/2=-mp/2$, put $c_p(t)=\int\xi p(y)e\rho$. Differentiate $c_p$ using the first identity in \eqref{eq:moment-stress} and test the $\xi$ and $y$ components of the second identity with $p(y)$ and $\xi p'(y)$, respectively. Eliminating $\int\varepsilon v_\xi v_y p'\rho$, we find
\[
 c_p'-\tfrac{m-1}{2}c_p
 =\int\xi\bigl(\varepsilon v_y^2p''-2\varepsilon Vv_y p'+pK\bigr)\rho .
\]
By \eqref{eq:gaussian-energy-tail}, $|c_p(t)|\le C_p$ uniformly in $j$ and $t\ge0$. Thus $e^{-(m-1)t/2}c_p(t)\to0$ as $t\to\infty$. Since $e^{-(m-1)t/2}\le e^{-t/2}$, the preceding integral bounds and $2|Vv_y|\le V^2+v_y^2$ give $|c_p(0)|\le C_p(h_j^{9/8}+h_j^{3/2})=o(h_j)$ upon integration from zero to infinity. Lemma~\ref{lem:dp-profile} now gives $\int pb\,d\gamma=0$ for all $m\ge2$. For $m=1$ this follows from the choice of $n(\tau_j)$. Since $b$ depends only on $y$, integrating out $\zeta$ leaves the one-dimensional Gaussian measure of variance two. By \cite{BakryGentilLedoux2014}, the Hermite polynomials are complete in $L^2$ for this measure. Thus $b$ is constant. Since $s_\varepsilon=o(h_j^2)$ at $\tau_j$, Proposition~\ref{prop:width-rigidity} implies $D+T=o(h_j^2)$ there, a contradiction.
\end{proof}

We return to the minimizing direction $n(\tau)$. By $q/2\le D+T+\sqrt{qA}$ and Lemma~\ref{lem:normalized-width} with $\kappa=1/8$, we have $q\le C(A+s_\varepsilon)$. Since $-B'=A+D/2$, $T\le C(q+A)$ and $q'\ge-q$, we obtain
\begin{equation}\label{eq:integrated-moments}
 \sup_{s\ge\tau}q(s)+\int_\tau^\infty(q+A+D+T)\,ds
 \le C\bigl(B(\tau)+(1+\tau)^2e^{-\tau}\bigr).
\end{equation}
For the supremum we used $q(s)\le(1-e^{-1})^{-1}\int_s^{s+1}q(t)\,dt$. Substituting $D+T\le q/2+\sqrt{qA}$ and $q\ge C^{-1}\varepsilon^2$ in \eqref{eq:dp-column}, we find $B\le C(q+\sqrt{qA}+q^{1/4}A^{3/4})\le C_0q+A/2$. Since $q\le C(A+s_\varepsilon)$, we have $B'+aB\le Cs_\varepsilon$ for some $a>0$. Hence $B(\tau)\le Ce^{-\eta\tau}$ for some $0<\eta<1$.

Write $M(\tau)=\int X\otimes X\,e\rho$ in a fixed horizontal basis. Testing the first identity in \eqref{eq:moment-stress} with $X_iX_j$ and applying Cauchy's inequality, we obtain $|M'|\le C\sqrt A+\int |X|^2K\rho$. Since $-B'\ge A$, \eqref{eq:weighted-dissipation} with $\phi=|X|^2$ gives $\int_\tau^{\tau+1}|M'|\,ds\le C\sqrt{B(\tau)}$. Differentiating $M(\tau)n(\tau)=q(\tau)n(\tau)$ and projecting onto $n(\tau)^\perp$, we find $|n'|\le C|M'|$ since the eigenvalue gap tends to $4\sigma$. Summing over unit intervals, we obtain a horizontal unit vector $n$ with $|n(\tau)-n|\le Ce^{-\eta\tau/2}$.

Fix $s\in(-1,1)$. If $u(X,z)\ge s$ in the original coordinates, take $R=\max(R_0,|X|,\sqrt{z_+/c})$, with $R_0$ fixed sufficiently large. By \eqref{eq:integrated-moments} we may choose $r\in[R,2R]$ with $A(2\log r)\le CR^{-2\eta}$. Since $cr^2\ge z$, $u(X,cr^2)\ge s$ by monotonicity. Applying Lemma~\ref{lem:phase-position} at $(X/r,0)$ and using the bound for $q$, we obtain $|X\cdot n(2\log r)|\le CR^{1-\eta}$. Since $|n(2\log r)-n|\le CR^{-\eta}$ and $|X|\le R$, we also have $|X\cdot n|\le CR^{1-\eta}$. Substituting the definition of $R$ and using $C|X\cdot n|^{1-\eta}\le |X\cdot n|/2+C_\eta$, we conclude that
\[
 u(X,z)\ge s\quad\Longrightarrow\quad
 |X\cdot n|\le C_s(1+|X\cdot n^\perp|+\sqrt{z_+})^{1-\eta}.
\]

The constancy of the limiting midpoint $b$ in the coordinate $\xi/h$ does not locate the plane of symmetry. We therefore study the first Gaussian moment in the fixed direction $n$ on the original length scale.

\begin{proposition}\label{prop:dp-sharp}
Let $n=\lim_{\tau\to\infty}n(\tau)$. For every $0<\delta<1$ and $s\in(-1,1)$,
\begin{equation}\label{eq:layers-tube}
 u(X,z)\ge s\ \Longrightarrow\
 |X\cdot n|\le C_{s,\delta}(1+|X\cdot n^\perp|+\sqrt{z_+})^\delta .
\end{equation}
With $\xi=X\cdot n$ in the rescaled variables, there is a $\beta\in\R$ such that
\[
 C_R:=\frac{R}{2\sigma}\int\xi e\rho\longrightarrow\beta\qquad(R\to\infty).
\]
\end{proposition}
\begin{proof}
We improve the decay of $q$ in the rotating coordinates. Fix $a>0$ and choose $s$ close enough to $-1$ for \eqref{eq:well-ball} to apply where $u<s$. If $|P|\le2\log R$ and $v\ge s$, the bound with exponent $1-\eta$ at $(RX,cR^2+R\zeta)$ and $|n(\tau)-n|\le CR^{-\eta}$ imply $|\xi|\le C_sR^{-\eta}\log R=o(1)$. Thus for $|P|\le\log R$ and $|\xi|>a$, we have $v<s$ on the ball of radius $a/2$ about $P$ for large $R$. Applying \eqref{eq:well-ball} in the original variables and \eqref{eq:gaussian-energy-tail} on $|P|>\log R$, we obtain $\int\xi^2K\rho\le a^2(A+D/2)+O_{a,m}(R^{-m})$ for every $m>0$. For $0<\kappa<1$ take $a^2=\kappa/4$ and $m=3$. Since $2(D+T)+a^2D/2\le3(D+T)$, Lemma~\ref{lem:normalized-width} with $\kappa/4$ and \eqref{eq:moment-q} give
\[
 q'\le-(1-\kappa)q+\kappa A+C_\kappa s_\varepsilon .
\]
For $0<\lambda<1$ choose $\alpha>0$ with $\lambda(1+\alpha C_0)<1$. Adding $\alpha B'=-\alpha(A+D/2)$ to the inequality for $q'$ and using $B\le C_0q+A/2$, we obtain $(q+\alpha B)'+\lambda(q+\alpha B)\le C_\lambda s_\varepsilon$ for sufficiently small $\kappa>0$. Since $s_\varepsilon=O((1+\tau)^2e^{-\tau})$, integration yields $q+B\le C_\lambda e^{-\lambda\tau}$. The same rate holds for the integral in \eqref{eq:integrated-moments}. Repeating the estimates for $n(\tau)-n$ and $X\cdot n$ with $\eta=\lambda$ proves \eqref{eq:layers-tube} for $\delta=1-\lambda$.

To prove convergence of $C_R$, take $\lambda=3/4$ and fix $\xi=X\cdot n$. By the second identity in \eqref{eq:moment-stress} tested against the constant vector $n$, $\int\varepsilon Vv_\xi\rho=\frac12\int\xi e\rho$. Thus when we test the first identity with $\xi$, the divergence term cancels the term arising from $dR/d\tau=R/2$ in the derivative of $C_R$. Hence
\begin{equation}\label{eq:first-moment-evolution}
 2\sigma\frac{d C_R}{d\tau}=R\int\xi(\varepsilon V^2+d/2)\rho,\qquad \tau=2\log R .
\end{equation}
By \eqref{eq:weighted-dissipation} with $\phi=X\cdot n$, the integral of $|dC_R/d\tau|$ over $[\tau,\tau+1]$ is at most $Ce^{\tau/2}B(\tau)^{3/4}\le Ce^{-\tau/16}$. Summation proves that $C_R$ has a finite limit $\beta$.
\end{proof}

\section{The two transition layers at prescribed heights}\label{sec:layers}

Let $n$ and $\beta$ be as in Proposition~\ref{prop:dp-sharp}. In this section and in the comparison argument of Section~\ref{sec:comparison}, we use the fixed coordinates $x=X\cdot n$, $y=X\cdot n^\perp$.

\begin{proposition}\label{prop:layers}
Fix $0<\eta<1$ and a compact subinterval $I$ of $(-1,1)$. For $|y|\le z^\eta$, $s\in I$ and all sufficiently large $z$, the equation $u(x,y,z)=s$ has exactly two roots $k_1^s(y,z)<k_2^s(y,z)$ with $u_x\ge c_I>0$ at the first and $u_x\le-c_I$ at the second. Uniformly in this range as $z\to\infty$,
\[
 b_s:=\frac{k_1^s+k_2^s}2\longrightarrow\beta,\qquad
 k_2^s-k_1^s\ge\left(\frac1{\sqrt{F''(1)}}-o(1)\right)\log z .
\]
\end{proposition}

For every $a>0$ we have
\begin{equation}\label{eq:well-tail}
 1+u+|Du|\le C_a e^{-\kappa|x|}
 \quad\text{if }|x|\ge C_a(1+|y|+\sqrt{z_+})^a,
\end{equation}
where $\kappa>0$ depends only on $F,c$. Indeed, for $s$ close to $-1$, \eqref{eq:layers-tube} with $\delta=\min\{a/2,1/2\}$ implies $u<s$ in the ball of radius $|x|/4$ about $(x,y,z)$ if $C_a$ is sufficiently large. It suffices to apply \eqref{eq:well-ball} on a cube inscribed in this ball.

\begin{proof}[Proof of Proposition~\ref{prop:layers}]
Enlarge $I$ to contain zero in its interior and increase $\eta$ if necessary so that $1/2<\eta<1$. We prove the estimates at $(y_0,H)$ for $H$ large, uniformly in $|y_0|\le H^\eta$. Set $L=H^{(1-\eta)/6}$. Let $W$ be the least number $\ge(\log H)^2$ such that $1+u+|Du|\le e^{-\kappa|x|/2}$ whenever $|y|+|z|\le H^5$ and $|x|\ge W$. By \eqref{eq:well-tail}, $W\le H^\delta$ for each fixed $\delta>0$ and all large $H$, so $\log W=o(\log H)$.

For $|b|\le2H^\eta$ and $W\le l\le 2H^\eta$, the average of the right hand side of \eqref{eq:horizontal-stress} over $[H/4,H/2]$ is at most $CW(l^{-1}+l/H)$, since $\int_\R u_z\,dz=2$. For $(b,l)=(0,2H^\eta)$ and $(y_0,\sqrt H)$ we can choose a common height $h$ in this interval at which neither right hand side exceeds four times its average. Then
\begin{gather*}
 \sup_{|x|\le2W}\int_{|y|<2H^\eta}\Phi(x,y,h)\,dy\le CWH^{\eta-1}\le CL^{-4},\\
 \int_{|y-y_0|<\sqrt H}\int_\R\Phi(x,y,h)\,dx\,dy\le CW^2/\sqrt H ,
\end{gather*}
where in the second estimate we have used the exponential decay for $|x|>2W$. By Harnack's inequality for $\Phi$, the first estimate gives $\Phi(x,y,h)\le CL^{-4}$ for $|x|\le2W$ and $|y|\le3H^\eta/2$. Arguing as in Lemma~\ref{lem:normal-maximum}, we obtain $\max_{|x|\le W}u(x,y,h)\ge1-CL^{-2}$ for these $y$. By monotonicity the same bound holds at every $z\ge h$.

We take $r=L$ to estimate $u_z$ and $r=W^2$ to count the roots. To locate their midpoint, we compare the first Gaussian moments at scales $W^2$ and $R=H^2$. For either choice of $r$, we take the translate $u(x,y+y_0,z+H-cr^2)$ so that the Gaussian at scale $r$ is centered at $(0,y_0,H)$ in the original variables. At each scale $M\ge r$ denote by $A_M,B_M$ the quantities $A,B$ for this translate and by $\widetilde C_M$ its first moment as in Proposition~\ref{prop:dp-sharp}, with $n$ fixed. With $P=M^{-1}(x,y-y_0,z-H-c(M^2-r^2))$, we have $M\xi=x$ and $e\rho\,dP=M^{-2}\rho(P)e(u)\,dx\,dy\,dz$. Since $W^4=o(L)$ and $L^2=o(H^\eta)$, the disk of radius $r^2$ about $(y_0,H)$ in the $(y,z)$-plane lies in $|y|\le3H^\eta/2$, $z\ge h$. For each $(y,z)$ in this disk, $u$ is exponentially close to $-1$ at $x=\pm W$ and attains a maximum of at least $1-CL^{-2}$ in between. Integrating $e(u)\ge|\partial_xG(u)|$ from each endpoint to a point of maximum, we obtain
\[
 \int_{-W}^W e^{-x^2/(4r^2)}e(u)\,dx
 \ge e^{-W^2/(4r^2)}(2\sigma-CL^{-4}).
\]
At $M=r$ the disk corresponds to $|Y|\le r$ and has Gaussian mass $1-e^{-r^2/4}$. Integrating over it gives $0\le B_r\le CW^2/r^2$.

First take $r=L$ and $L\le M\le L+1$. In the original variables we have
\[
 A_M=\int_{\R^3}\left(cu_z+\frac{P\cdot Du}{2M}\right)^2\rho(P)\,dx\,dy\,dz.
\]
The center of the Gaussian moves by at most $CL$ as $M$ varies in this interval. Thus in the unit ball about any point with $|x|\le2W$, $|y-y_0|,|z-H|\le L$, we have $|P|\le C$, $\rho(P)\ge C^{-1}$ and $|P\cdot Du|/(2M)\le C/L$. Since $|D\log u_z|\le C$, the values of $u_z$ on the ball are comparable. Restricting the integral for $A_M$ to this ball, we find $u_z^2\le C(A_M+L^{-2})$ at the center of the ball. Since $\int_L^{L+1} A_M\,2\,dM/M\le B_L\le CW^2/L^2$ by \eqref{eq:moment-q}, averaging in $M$ yields $u_z\le CW/\sqrt L$.

With this bound on $u_z$, the right hand side of \eqref{eq:horizontal-stress} is at most $CW^2L^{-1/4}$ for $l=L^{1/4}$ and $|b-y_0|,|z-H|<L/2$. Again by Harnack's inequality, $\Phi(x,b,z)\le CW^2L^{-1/4}$ for $|x|\le2W$. Since $\log W=o(\log L)$, we have $W^2 L^{-1/4}=o(W^{-12})$. Using the exponential decay for $|x|\ge W$ and the definition of $\Phi$, we obtain, for all $x$ and $|y-y_0|,|z-H|<L/2$,
\begin{equation}\label{eq:layers-hamiltonian}
 0\le F(u)-u_x^2/2\le CW^{-12},\qquad |u_y|+u_z\le CW^{-6}.
\end{equation}
We count the roots of $u(x,y,z)=s$ for $s$ in the larger interval $I_W=[-1+W^{-1},1-W^{-1}]$. Since $F(s)\ge C^{-1}W^{-2}$ on $I_W$, \eqref{eq:layers-hamiltonian} implies $G'(s)/2\le|u_x|\le G'(s)$ at each root. All roots are simple and lie in $(-W,W)$, so their number is locally constant in $(y,z,s)$ and hence constant for $|y-y_0|,|z-H|<L/2$, $s\in I_W$. Since $u(\pm W,y,z)<\min I_W$ and $\max_{|x|\le W}u(x,y,z)\ge1-CL^{-2}>\max I_W$, the number of roots is even and at least two.

Now take $r=W^2$. The disk of radius $r^2=W^4=o(L)$ about $(y_0,H)$ lies in this rectangle. For each $(y,z)$ in the disk we integrate $e(u)\ge|\partial_xG(u)|$ over $\{x:u(x,y,z)\in I_W\}$, changing variables from $x$ to $s=u(x,y,z)$ on each branch. After integration over the disk, each branch contributes at least
\[
 e^{-W^2/(4r^2)}(1-e^{-r^2/4})\int_{I_W}G'(s)\,ds
 \ge \sigma-CW^{-2}
\]
to the Gaussian energy at scale $r$. As this energy is at most $2\sigma$, there are exactly two roots $k_1^s<k_2^s$, and the two integrals of $|\partial_xG(u)|$ account for all but $O(W^{-2})$ of the energy. We have $u_x>0$ at $k_1^s$ and $u_x<0$ at $k_2^s$, with $|u_x|\ge\frac12\min_I G'$ at both roots for $s\in I$.

To bound the distance between the roots at height $H$ from below, we use the second estimate for $\Phi$ at height $h$. Averaging over $|y-y_0|\le\sqrt H/W^3$ gives a point $y_1$ in this interval with $\int_\R\Phi(x,y_1,h)\,dx\le CW^5/H$. Since $|y_1|\le3H^\eta/2$, we have $\max_x u(x,y_1,h)\to1$. Let $x_1$ be a point where this maximum is attained. Since $u_x(x_1,y_1,h)=0$, Harnack's inequality for $\Phi$ on the unit ball gives
\[
 (1-u(x_1,y_1,h))^2\le C F(u(x_1,y_1,h))\le C\int_\R\Phi(x,y_1,h)\,dx\le CW^5/H.
\]
By $u_y^2\le\Phi$ and Cauchy's inequality, $\int_\R|u(x,y_1,h)-u(x,y_0,h)|^2\,dx\le C/W$. Since $|Du|$ is bounded, the difference tends to zero uniformly in $x$. Now $|\partial_x g^{-1}(u)|\le1$ and $g^{-1}(t)=-\log(1-t)/\sqrt{F''(1)}+O(1)$ as $t\uparrow1$. Hence $u(x,y_1,h)\ge(1+\max I)/2$ on an interval about $x_1$ of length at least $(\log H-5\log W)/\sqrt{F''(1)}-C$. For large $H$, $u(x,y_0,H)\ge u(x,y_0,h)>\max I$ on this interval. Thus the interval lies between $k_1^s(y_0,H)$ and $k_2^s(y_0,H)$ for every $s\in I$. The lower bound on their distance follows since $\log W=o(\log H)$.

For $s\in I_W$, \eqref{eq:layers-hamiltonian} gives $\partial_s k_i^s=1/u_x(k_i^s,y,z)=(-1)^{i+1}/G'(s)+O(W^{-12}/G'(s)^3)$. Averaging over $i=1,2$ cancels the leading terms and gives $|\partial_s b_s|\le CW^{-6}$ since $G'(s)\ge C^{-1}/W$. Differentiating in $y,z$ at $s=0$ gives $|D_{y,z}b_0|\le CW^{-6}$.

We keep the translate with $r=W^2$ fixed as $M$ varies. For every $m>0$, with $\varepsilon=M^{-1}$, we have
\[
 \int_{|M\xi|>W}(1+M|\xi|)(e+\varepsilon V^2+d)\rho\,dP=O_m(H^{-m})
\]
uniformly for $r\le M\le R$ and $|y_0|\le H^\eta$. For $|P|\le H$, $M\le H^2$ implies $|y|+|z|\le CH^4\le H^5$. Thus on this ball, wherever $|M\xi|>W$, we have $e\le CM e^{-\kappa W/2}$ and $\varepsilon V^2+d\le C(M^2+|P|^2)e$. Since $W\ge(\log H)^2$, $e^{-\kappa W/2}=o(H^{-m})$ for every $m>0$. On $|P|>H$, \eqref{eq:gaussian-energy-tail} with $k=1$ bounds the integral by $CM^3e^{-H^2/8}$, uniformly in the center by \eqref{eq:column-estimates}. The same $O_m(H^{-m})$ bound holds for the original wave at $M=R$.

At scale $r=W^2$ the integral over $|x|>W$ contributes $O_m(H^{-m})$ to $\widetilde C_r$. On $|x|\le W$ we may restrict the integral to the two branches over the disk, replace $e(u)$ there by $|\partial_xG(u)|$ and omit the factor $e^{-x^2/(4r^2)}$, with a total error of $O(W^{-1})$. Indeed, the two branches account for all but $O(W^{-2})$ of the energy and $|x|(1-e^{-x^2/(4r^2)})\le C/W$. For each $(y,z)$ in the disk, changing variables as above gives $\int_{\{u\in I_W\}}x|\partial_xG(u)|\,dx=2\int_{I_W}b_sG'(s)\,ds$. Throughout the disk, $|b_s-b_0|\le CW^{-6}$ and $|b_0(y,z)-b_0(y_0,H)|\le Cr^2W^{-6}=CW^{-2}$. We may therefore replace $b_s$ in this integral by $b_0(y_0,H)$. Since $|b_0(y_0,H)|\le W$, the errors from $\sigma-\int_{I_W}G'=O(W^{-2})$ and the Gaussian mass $e^{-r^2/4}$ outside the disk contribute only $O(W^{-1})$. Thus $\widetilde C_r=b_0(y_0,H)+O(W^{-1})$.

For the same translated wave, integrate \eqref{eq:first-moment-evolution} from $2\log r$ to $2\log R$. We estimate the integral over $|M\xi|\le W$ using $-B'=A+D/2$ from \eqref{eq:moment-q}. The tail contributes at most $CH^{-1}\log H$ over the whole interval. Hence $|\widetilde C_R-\widetilde C_r|\le W(B_r-B_R)/(2\sigma)+O(H^{-1}\log H)=O(W^{-1})$ since $0\le B_R\le B_r\le CW^{-2}$. In particular, $\widetilde C_R-b_s(y_0,H)=O(W^{-1})$ uniformly for $|y_0|\le H^\eta$ and $s\in I$.

At scale $R=H^2$, the Gaussian centers for $\widetilde C_R$ and $C_R$ differ by $(0,y_0,H-cr^2)$, a vector of length $O(H)$. For $P_0$ on the segment joining them, put $P=((x,y,z)-P_0)/R$. By \eqref{eq:column-estimates}, the gradient $\nabla_{P_0}(R^{-2}\rho(P))=P\rho(P)/(2R^3)$ has $L^1(e(u)\,dx\,dy\,dz)$ norm at most $C/R$. Integrating along this segment on $|x|\le W$ and applying the tail estimate to both waves on $|x|>W$, we obtain $|\widetilde C_R-C_R|\le CHW/R+O(H^{-1})=o(1)$. Since $C_R\to\beta$ by Proposition~\ref{prop:dp-sharp}, the proof is complete.
\end{proof}

\section{Comparison across vertical planes}\label{sec:comparison}

We first consider the case of a plane of multiplicity two. Write $k_i(y,z)=k_i^0(y,z)$ for the two roots of $u(x,y,z)=0$ in Proposition~\ref{prop:layers}. By \eqref{eq:layers-hamiltonian}, $|u_y|+u_z=o(1)$ at these points. Since $u_x$ is positive at $k_1$ and negative at $k_2$, it follows from Lemma~\ref{lem:stationary} that
\[
 u(k_1(y,z)+x,y,z)=g(x)+o(1),\qquad
 u(k_2(y,z)+x,y,z)=g(-x)+o(1)
\]
uniformly for bounded $x$ and $|y|\le z^{4/5}$ as $z\to\infty$.

Fix $\lambda>\beta$. Since the midpoint estimate in Proposition~\ref{prop:layers} does not cover all $y$, we tilt $x=\lambda$ in opposite directions on either side of $y=0$. For $K>1$, $0<\delta<1/4$ and $T=\delta^{-3/2}$, the plane $y=0$ divides $\{\delta|y|<x-\lambda<KT,\ |z|<T\}$ into two triangular prisms.

Take $\alpha=\delta$ for $y>0$ and $\alpha=-\delta$ for $y<0$. For either sign, let $v(x,y,z)=u(x-d,y+\alpha d,z)$ be the reflection of $u$ across $x=\lambda+\alpha y$ on all of $\R^3$, where $d=2(x-\lambda-\alpha y)/(1+\alpha^2)$. Put $w=v-u$ and $w_-=\max\{-w,0\}$. Then $(L_0-Q)w=0$ with $Q=\int_0^1 F''(u+sw)\,ds$.

Choose a compact subinterval $I$ of $(-1,1)$ with $0$ in its interior and $F''\ge\mu_0>0$ on $[-1,1]\setminus I$. To bound $w_-$ near $z=T$ we use the midpoint estimate at both $y$ and $y+\alpha d$.

\begin{lemma}\label{lem:wedge-wells}
For each $C_0>0$ there is $z_0=z_0(\lambda,C_0)$ independent of $\delta$ such that $Q\ge\mu_0$ on $\{w<0\}$ for both reflections whenever $z_0\le z\le C_0T$, $d>0$, $2|y|\le z^{4/5}$ and $\lambda+\alpha y\ge(\lambda+\beta)/2$.
\end{lemma}
\begin{proof}
Suppose $v<u$. We need only show that $(v,u)\cap I=\emptyset$, for then $F''\ge\mu_0$ on $[v,u]$. Otherwise take $s\in(v,u)\cap I$ and put $y'=y+\alpha d$. Since $u>s\ge\min I$, \eqref{eq:layers-tube} with exponent $1/4$ gives $d\le 2x-(\lambda+\beta)\le Cz^{1/4}$. As $z\le C_0T$, we have $\delta\le(C_0/z)^{2/3}$ and $|y'-y|=\delta d\le Cz^{-5/12}$. In particular, the whole segment from $y$ to $y'$ lies in $[-z^{4/5},z^{4/5}]$. By Proposition~\ref{prop:layers} with $\eta=4/5$, $u(\cdot,y,z)>s$ precisely between the two roots $k_1^s(y,z)$ and $k_2^s(y,z)$. Moreover, $b_s(y,z)=\beta+o(1)$ uniformly for $s\in I$ and $|y|\le z^{4/5}$. At either root along the segment we have $|u_x|\ge c_I$, so $|\partial_y k_i^s|=|u_y/u_x|\le C$. Thus each root moves by at most $C\delta d$ as $y$ changes to $y'$, while the $x$-coordinate decreases by $d$. For the chosen $s$ we have $x<k_2^s(y,z)$. Using $x-d=2(\lambda+\alpha y)-x+\alpha^2d$, we obtain
\begin{gather*}
 x-d-k_1^s(y',z)\ge 2(\lambda+\alpha y-b_s(y,z))-C\delta d\ge\lambda-\beta-o(1)>0,\\
 k_2^s(y',z)-(x-d)\ge d(1-C\delta)>0 .
\end{gather*}
It follows that $v=u(x-d,y',z)>s$, contrary to the choice of $s$.
\end{proof}

For $\delta>0$ the two reflected waves need not agree on the common face $y=0$. In view of the factor $e^{cz}$ in the flux bound, we show that both fluxes vanish there above a height independent of $\delta$.

\begin{lemma}\label{lem:comparison-on-y-zero}
For each $K>1$ there is $z_*=z_*(\lambda,K)>0$ such that, for both reflections and all sufficiently small $\delta>0$,
\[
 v(\lambda+r,0,z)>u(\lambda+r,0,z)
 \qquad(z_*\le z\le KT,\quad 0<r\le KT).
\]
\end{lemma}
\begin{proof}
Use the horizontal coordinates $t=(x-\lambda-\alpha y)/\sqrt{1+\alpha^2}$ and $\eta=(y+\alpha(x-\lambda))/\sqrt{1+\alpha^2}$, so that the reflecting plane is $t=0$. Write $z'$ for the vertical coordinate. Fix $C_0>0$. We first prove that for all sufficiently large $H\le C_0T$, $|\eta_0|\le C_0H^{3/5}$ and $0<t\le2H^{1/4}$,
\begin{equation}\label{eq:local-reflection}
 w(t,\eta_0,H)\ge t\exp[-C(t+H^{1/48})],
\end{equation}
where $C$ and the lower bound on $H$ are independent of $\delta$. To include points arbitrarily close to the reflecting plane we estimate $w/t$. Since $w\in C^3$ is odd in $t$, the function $\widetilde w(Z,\eta,z')=w(|Z|,\eta,z')/|Z|$, $Z\in\R^3$, extends as a $C^2$ function across $Z=0$. Applying the identity in \cite[(2.1)]{DipierroEtAl2025} to the Laplacian, we obtain
\[
 (\Delta_{\R^5}+c\partial_{z'})\widetilde w=Q(|Z|,\eta,z')\widetilde w.
\]
Let $L=\sqrt H$. In the cube $|Z_i|,|\eta-\eta_0|,|z'-H|<3L$ we have $z'\asymp H$, $|y|=O(H^{3/5})$ and $\delta|y|\le CH^{-1/15}$ since $H\le C_0T$. For large $H$ these bounds imply $2|y|\le(z')^{4/5}$ and $\lambda+\alpha y\ge(\lambda+\beta)/2$. Applying Lemma~\ref{lem:wedge-wells} with $2C_0$ in place of $C_0$ for $Z\ne0$ and using continuity at $Z=0$, we find $Q\ge\mu_0$ wherever $\widetilde w<0$. Also $|\widetilde w|\le C$ since $w$ vanishes on $t=0$ and its derivatives are bounded. Comparing $(\widetilde w)_-$ with the exponentials used in the proof of \eqref{eq:well-ball}, now in five dimensions, we obtain $(\widetilde w)_-\le\varepsilon_H:=Ce^{-L/C}$ in the concentric cube of half-side $L$.

Consider the point $(x,y,z')=(k_2(\eta_0,H),\eta_0,H)$ on the zero level set of $u$. By Proposition~\ref{prop:layers} and \eqref{eq:layers-tube}, $0<t=O(H^{1/48})$ and $\eta=\eta_0+o(1)$. Since $\alpha y=o(1)$, $\delta d=o(1)$ and the midpoint of the two zeros tends to $\beta$, the reflected point satisfies
\[
 (x-d,y+\alpha d)=(k_1(\eta_0,H)+2(\lambda-\beta)+o(1),\eta_0+o(1)).
\]
By the convergence to $g$ near $k_1$ and the gradient bound, $w=g(2(\lambda-\beta))+o(1)$ uniformly in $\eta_0,\delta$. As $g(2(\lambda-\beta))>0$ and $t=O(H^{1/48})$, we have $\widetilde w\ge C^{-1}H^{-1/48}$.

In the cube of half-side $L$, the positive function $\widetilde w+2\varepsilon_H$ solves an elliptic equation with potential $Q\widetilde w/(\widetilde w+2\varepsilon_H)$ bounded by $\|F''\|_\infty$. For $0<t\le2H^{1/4}$, join the point corresponding to the second zero $k_2(\eta_0,H)$ to $(Z,\eta_0,H)$ with $|Z|=t$ by a chain of $O(t+H^{1/48})$ overlapping unit balls in the cube. Harnack's inequality along this chain gives $\widetilde w(Z,\eta_0,H)+2\varepsilon_H\ge\exp[-C(t+H^{1/48})]$. Since $t+H^{1/48}=o(\sqrt H)$, we can subtract $2\varepsilon_H$ and multiply by $t$ to obtain \eqref{eq:local-reflection}, increasing $C$ if necessary. For $y=0$ and $0<x-\lambda\le z^{1/4}$ we can now take $H=z$ and $C_0=K$ to conclude that $w>0$ for all sufficiently large $z\le KT$.

For $z^{1/4}<r\le KT$ we extend the comparison to $(\lambda+r,0,z)$ by a barrier. Put $m=\sqrt{F''(-1)}$ and choose $C$ so that $2mC>3+c^2/(4m^2)$. Set $W=r^{1/12}$, $\ell=r-W$, $m_\pm=m\pm C/r$, and $H=z+c\ell/(2m_-)$. For large $r$ we have $m_->m/2$. Write $h=x-\lambda-W$. On the square $h=0$, $|y|,|z'-H|\le r^{3/5}$, we have $z'\asymp z+r\le C_KT$, $|\eta|=O((z')^{3/5})$ and $t=W+O_K(r^{-1/15})$ since $r\le KT$. Thus $0<t\le2(z')^{1/4}$ for large $r$, and $(z')^{1/48}\le CW$ since $z<r^4$. Taking $C_0$ sufficiently large in terms of $K$, we apply \eqref{eq:local-reflection} at height $z'$ with $\eta_0=\eta$ to obtain $w\ge A:=e^{-C_1W}$ throughout the square, with $C_1$ independent of $r,z,\delta$.

In the half-space $h>0$ consider
\[
 B=Ae^{-m_+h}
 -6e^{-m_-h-r^{1/10}}\cosh\frac{y}{\sqrt r}
       \cosh\frac{z'-H+ch/(2m_-)}{\sqrt r}.
\]
On the square in $h=0$ we have $B\le A\le w$. On the rest of this plane at least one of the hyperbolic cosines is bounded below by $\tfrac12e^{r^{1/10}}$, so $B\le-2\le w$. If $B>w$, then $B>-2$, so the two hyperbolic cosines in $B$ imply $|y|+|z'|\le C(r^4+h)^2$. It follows from \eqref{eq:well-tail} with $a=1/128$ that $1+u\le Ce^{-\kappa(W+h)}$. As $-1<v<u+B\le u+A$ and $F\in C^3$, we have $|Q-m^2|\le C(A+e^{-\kappa W})=o(1/r)$.

In the second term of $B$, the shift $ch/(2m_-)$ makes the cross term from $\partial_h^2$ cancel the contribution of $c\partial_{z'}$. Applying $L_0$ to the two terms in $B$ multiplies them by $m_+^2\ge m^2+1/r$ and $m_-^2+(2+c^2/(4m_-^2))/r\le m^2-1/r$, respectively. Thus $(L_0-Q)(B-w)\ge0$ on $\{B>w\}$. By the bound on $|y|+|z'|$, any sequence in $\{B>w\}$ tending to infinity satisfies $h\to\infty$, so $B-w\le Ae^{-mh}+1+u\to0$. Since $Q>0$ there, the maximum principle implies $w\ge B$. At $(h,y,z')=(\ell,0,z)$ both hyperbolic cosines equal one by the choice of $H$, so $e^{m_+\ell}w\ge A-6e^{2C-r^{1/10}}>0$ for large $r$ since $A=e^{-C_1r^{1/12}}$.
\end{proof}

\begin{proof}[Completion of the proof of Theorem~\ref{thm:reflection}]
We integrate \eqref{eq:comparison-flux} for $u$ and its reflection $v$ over each prism, using $|\mathcal J|\le Ce^{cz}w_-$. On the outer face $x=\lambda+KT$ we have $|y|\le KT/\delta=KT^{5/3}$. For $z\le KT$, \eqref{eq:well-tail} with $a=1/2$ gives $w_-\le1+u\le Ce^{-\kappa KT}$, with $\kappa$ independent of $K$. Decrease $\kappa$ so that $\kappa(\kappa+c)<\mu_0$, and fix $K=2+c/\kappa$.

To estimate $w_-$ at $z=T$, consider the larger range $T/K\le z\le KT$. If $u\ge\min I$, then in either triangle $|x|\le C_K T^{1/12}$ by \eqref{eq:layers-tube} with exponent $1/20$. In particular $|y|\le(x-\lambda)/\delta\le C_K T^{3/4}=o(z^{4/5})$, so Lemma~\ref{lem:wedge-wells} applies wherever $v<u$ and $u\ge\min I$. If $v<u<\min I$, then $F''\ge\mu_0$ throughout $[v,u]$. Thus $Q\ge\mu_0$ on $\{w<0\}$ in this range, and we compare $-w$ there with
\[
 2e^{-(c+\kappa)(z-T/K)}+2e^{-\kappa(KT-z)}.
\]
By our choice of $\kappa$ this function is a supersolution of $L_0-\mu_0$. It dominates $w_-$ at $z=T/K,KT$ and on the outer face for large $T$. On the reflecting face $w=0$, and on $y=0$ we have $w_-=0$ by Lemma~\ref{lem:comparison-on-y-zero}. Applying the maximum principle and evaluating at $z=T$, we obtain $e^{cT}w_-\le Ce^{-\kappa T/K}$. On the outer face $e^{cz}w_-\le Ce^{(c-\kappa K)T}$ for $-T\le z\le T$.

Since the area of each face is $O_K(T^2/\delta)$, the fluxes across the top and the outer face are $O_K(T^2\delta^{-1}e^{-\kappa T/K})=o(1)$. On the bottom $e^{cz}=e^{-cT}$, so the flux is $O_K(T^2\delta^{-1}e^{-cT})$, and on the reflecting face the flux vanishes. Extend both traces of $\mathcal J$ on the common face by zero to $\{y=0,\ x>\lambda\}$. Lemma~\ref{lem:comparison-on-y-zero} and \eqref{eq:well-tail} bound their absolute values by the integrable function $Ce^{cz-\kappa r}\mathbf1_{\{z\le z_*\}}$, $r=x-\lambda>0$. Let $u_\lambda(x,y,z)=u(2\lambda-x,y,z)$. As $\delta\downarrow0$, the two planes approach $x=\lambda$, so both fields $p_v$ converge locally uniformly to $p_{u_\lambda}$ on $\R^2\times(-1,1)$. The traces thus have the same pointwise limit. Since the outward normals are opposite, the sum of the two fluxes tends to zero by dominated convergence.

The net outward fluxes of the two prisms are nonnegative by \eqref{eq:comparison-flux} and their sum tends to zero. Each point with $x>\lambda$, $y\ne0$ and $u>u_\lambda$ lies in one of the prisms and satisfies $u>v$ for all sufficiently small $\delta$. Applying Fatou's lemma to the lower bound for $\operatorname{div}\mathcal J$ in \eqref{eq:comparison-flux}, extended by zero outside the prisms, we obtain $Du=p_{u_\lambda}(X,u)$ almost everywhere on $\{x>\lambda,\ u>u_\lambda\}$ and hence everywhere there by continuity. Since $u=u_\lambda$ on $x=\lambda$, the argument following \eqref{eq:comparison-flux} now shows that $u\le u_\lambda$ for $x>\lambda$. Let $\lambda\downarrow\beta$. Repeating the comparison from the left, with $-x$ in place of $x$ and limiting midpoint $-\beta$, proves symmetry about $x=\beta$.

In the cylindrical case, choose any horizontal direction as the $x$-direction and let $x=\beta$ be the plane through the axis. We have already shown in the proof of Proposition~\ref{prop:circle-reflect} that $u\le u_\lambda$ on $x>\lambda$ for every $\lambda>\beta$. Thus in either case we may take $\lambda=(x_1+x_2)/2$ for $\beta\le x_1<x_2$ and conclude that $u(x_2,y,z)\le u(x_1,y,z)$. Hence $u_x\le0$ on $x>\beta$. The derivative $u_x$ cannot vanish identically on $x>\beta$, since $u>-1$ and $u(x,y,z)\to-1$ as $x\to\infty$ at fixed $y,z$, by \eqref{eq:layers-tube} or the quadratic height growth in the cylindrical case. The strong maximum principle for $L_0u_x=F''(u)u_x$ and Hopf's lemma give $u_x<0$ in the half-space and $u_{xx}<0$ on its boundary.
\end{proof}

\begin{proof}[Proof of Corollary~\ref{cor:two-rays}]
If $u$ is axially symmetric, every tangent flow at infinity is invariant under rotations about the $z$-axis. Thus the limit cannot be a vertical plane. By the proof of Proposition~\ref{prop:circle-reflect}, $\gamma^s(X)\sim c|X|^2/2$ for every fixed $s$. Suppose now that $u$ is not axially symmetric. Then every tangent flow at infinity is a plane of multiplicity two. In the coordinates of Section~\ref{sec:layers} the reflection plane is $x=\beta$. Along any ray $X=X_0+re$ with $|e|=1$ and $e\cdot n\ne0$, we have $|x|\asymp r$ and $|y|=O(r)$. Substituting $z=\gamma^s(X)$ in \eqref{eq:layers-tube}, we obtain $\sqrt{z_+}\ge C^{-1}r^{1/\delta}-O(r)$ for every fixed $0<\delta<1$. Given $m>0$, choose $1/\delta>\max\{1,m/2\}$. Then $\gamma^s(X)/r^m\to+\infty$. Thus a polynomial upper bound even along an unbounded sequence forces $e\cdot n=0$, which is impossible for two nonparallel horizontal directions.

To prove the upper bound, translate the reflection plane to $x=0$. Take $\eta=1/(1+\epsilon)$ and let $z$ be the right hand side of the asserted bound with $C\ge1$. Then $z\ge C$ and $|y|\le z^\eta$. For $C$ sufficiently large, Proposition~\ref{prop:layers} and symmetry give $k_2^s=-k_1^s>\log z/(2\sqrt{F''(1)}+\epsilon)\ge|x|$ uniformly for $s\in I$. Thus $u(x,y,z)>s$ and $\gamma^s(x,y)<z$.
\end{proof}

\begin{proof}[Proof of Corollary~\ref{cor:period}]
Suppose $u$ has a nonzero period. In the cylindrical case, translation by this period would fix the unique lowest point of each level set, a contradiction. Translate the reflection plane $x=\beta$ to $x=0$. The period preserves $\{u_x=0\}=\{x=0\}$ and cannot be vertical since $u_z>0$. Up to sign it is $L(0,a,b)$ with $L,a>0$ and $a^2+b^2=1$. Put $\eta=ay+bz$, $t=az-by$. Then $u$ is $L$-periodic in $\eta$ and $u_z=a u_t+b u_\eta>0$.

At fixed $t$ we have $\eta=(y+bt)/a$, so $0\le y\le aL$ covers one period in $\eta$, with $z=(t+by)/a=t/a+O(1)$. As $t\to\infty$, $k_2(y,z)\to\infty$ uniformly over the period. The convergence near $k_2$, evenness in $x$ and strict decrease for $x>0$ imply $u=g(k_2(y,z)-|x|)+o(1)$ uniformly for $x\in\R$ and $\eta$ in this period. For functions even in $x$ we may therefore apply the estimate on the half-line in the proof of \eqref{eq:radial-gap}, taking $m=0$ and both radii equal to $k_2(y,z)$. The quadratic form of $-\partial_{xx}+F''(u)$ is bounded below by $-o(1)$ times the squared $L^2$ norm, uniformly in $\eta$. Choose $T$ so large that for $t\ge T$ we may use $-\pi^2/(2L^2)$ as the lower bound for the Rayleigh quotient. For $t\le T$, it follows from \eqref{eq:well-tail} and the limit of $u$ as $z\to-\infty$ that $u\to-1$ uniformly in $\eta$ as $|x|+|t|\to\infty$. Hence $F''(u)>0$ outside a large closed disk in $(x,t)$ for $t\le T$.

Suppose $u_\eta\not\equiv0$. Since $u_\eta$ has mean zero over each period, it is positive somewhere. Enlarging the disk if necessary, let $M>0$ be the maximum of $u_\eta/u_z$ for $(x,t)$ in the disk and $\eta$ in one period. Put $w=(u_\eta-Mu_z)_+$ and $\chi=e^{-\varepsilon\sqrt{1+x^2+t^2}}$. Test the linearized equation for $u_\eta-Mu_z$ with $\chi^2w$ on $\R^2\times(\R/L\mathbb Z)$. Integration by parts and periodicity give
\[
 \int\bigl(|D(\chi w)|^2+F''(u)\chi^2w^2\bigr)
 =\int(|D\chi|^2-ca\chi\chi_t)w^2
 \le(\varepsilon^2+ca\varepsilon)\int\chi^2w^2 .
\]
For each $(x,t)$ choose an interval of length $L$ in $\eta$ starting at a zero of $u_\eta$. Since $u_\eta$ is periodic and $u_z>0$, $w$ vanishes at both endpoints. Applying the Poincar\'e inequality on this interval and integrating in $(x,t)$, we find $\int\chi^2w_\eta^2\ge(\pi/L)^2\int\chi^2w^2$. For $t\ge T$ we apply the preceding lower bound for the quadratic form in $x$ to $\chi w$, which is even in $x$. For $t\le T$ the form is nonnegative because $w=0$ on the disk and $F''(u)>0$ outside it. Thus the left hand side is at least $\pi^2/(2L^2)\int\chi^2w^2$. Taking $\varepsilon$ sufficiently small gives $w=0$, so $u_\eta\le Mu_z$ everywhere. Equality holds at a point of the disk by the choice of $M$. The strong maximum principle then gives $u_\eta=Mu_z>0$ everywhere, contrary to periodicity.

Hence $u_\eta\equiv0$ and $u=v(x,t)$ with $v_t=u_z/a>0$ and $\Delta v+acv_t=F'(v)$. Since $v(x,az)=u(x,0,z)\to1$ as $z\to+\infty$, Corollary~\ref{cor:planar-uniqueness} identifies $v$ up to translation.

Finally assume that $u$ has no nonzero period and is not axially symmetric. In the coordinates of Corollary~\ref{cor:two-rays}, $x=0$ is a plane of symmetry. The height $\gamma^0$ has a polynomial upper bound along the positive $y$-axis and hence along its image under any vertical reflection symmetry of $u$. By the same corollary, the reflected ray must point in the positive or negative $y$-direction. Thus every vertical plane of symmetry has the form $x=\mathrm{const}$ or $y=\mathrm{const}$. There is at most one of each, since composing reflections in distinct parallel planes would give a nonzero period.
\end{proof}

\bibliographystyle{amsalpha}
\bibliography{main}
\end{document}